\documentclass[10pt]{article}
\usepackage[paperwidth=171mm,paperheight=246mm,left=18mm,right=18mm,top=26.6mm,bottom=21mm,headheight=12pt,headsep=13.5pt,footskip=24.5pt]{geometry}
\usepackage{amsmath,amsthm}
\IfFileExists{newtxtext.sty}{%
  \IfFileExists{newtxmath.sty}{%
    \usepackage[T1]{fontenc}%
    \usepackage{newtxtext,newtxmath}%
  }{\usepackage{lmodern,amssymb}}%
}{\usepackage{lmodern,amssymb}}
\usepackage{enumitem}
\usepackage{titlesec}
\usepackage{fancyhdr}
\usepackage{xcolor}
\usepackage[bookmarksnumbered,colorlinks=true,linkcolor=teal!60!black,citecolor=teal!60!black,urlcolor=teal!60!black]{hyperref}
\newtheorem{theorem}{Theorem}[section]
\newtheorem{proposition}[theorem]{Proposition}
\newtheorem{lemma}[theorem]{Lemma}
\newtheorem{corollary}[theorem]{Corollary}
\theoremstyle{definition}
\newtheorem{definition}[theorem]{Definition}
\theoremstyle{remark}
\newtheorem{remark}[theorem]{Remark}
\numberwithin{equation}{section}
\newcommand{\R}{\mathbb R}
\newcommand{\Sc}{S_c^+}
\newcommand{\Gc}{\mathcal G_c}
\newcommand{\Sg}{\mathcal S}
\newcommand{\dd}{\,dx}
\newcommand{\norm}[1]{\left\|#1\right\|}

\DeclareMathOperator{\dist}{dist}
\setlist[enumerate]{leftmargin=1.8em,itemsep=3pt,topsep=5pt}
\titleformat{\section}{\normalfont\bfseries}{\thesection.}{0.65em}{}
\titlespacing*{\section}{0pt}{15pt plus 3pt minus 2pt}{9pt plus 2pt minus 1pt}
\titleformat{\paragraph}[runin]{\normalfont\bfseries}{}{0pt}{}[.]
\titlespacing*{\paragraph}{0pt}{8pt plus 2pt minus 1pt}{0.6em}
\allowdisplaybreaks[2]

\hypersetup{pdftitle={Two positive normalized solutions of critical Kirchhoff equations on bounded star-shaped domains},pdfauthor={},pdfsubject={Normalized critical Kirchhoff equations}}
\begin{document}
\thispagestyle{plain}

\begin{center}
{\Large Two positive normalized solutions of critical Kirchhoff equations on star-shaped bounded domains\footnotemark[1]\par}

\vspace{18pt}

{\large Xiaoyun Wang  and  Qilin Xie\footnotemark[2]\par}

\vspace{8pt}

{\small Guangdong University of Technology,\\
School of Mathematics and Statistics,\\
Guangzhou, Guangdong 510520, P.R. China\par}
\end{center}
\footnotetext[1]{This work was supported by the Guangdong Basic and Applied Basic Research Foundation (Grant No.~2026A1515012458).}
\footnotetext[2]{Corresponding author. E-mail: xieql@gdut.edu.cn}

\vspace{8pt}

\noindent\textbf{Abstract}
\smallskip

We study the Dirichlet problem for the Sobolev-critical Kirchhoff equation
\[
-\left(a+b\int_\Omega |\nabla u|^2\dd\right)\Delta u+\lambda u
=u^5+\mu u^{q-1},\qquad \int_\Omega u^2\dd=c,
\]
on a smooth bounded domain $\Omega\subset\R^3$ that is star-shaped with respect to the origin. For fixed $a,b,\mu>0$ and every $2<q<6$, we prove that the problem admits two distinct positive normalized solutions for every sufficiently small $c>0$: a ground state $u_c$ that locally minimizes the constrained energy, and a mountain-pass solution $\widetilde u_c$ at a higher energy.

As $c\to0$, the rescaled ground state $u_c/\sqrt c$ converges strongly in $H_0^1(\Omega)$ to the positive $L^2$-normalized first Dirichlet eigenfunction. Its energy satisfies $\nu_c/c\to a\lambda_1/2$, and its multiplier satisfies $\lambda_c\to-a\lambda_1$, where $\lambda_1$ is the first Dirichlet eigenvalue. The mountain-pass solution converges weakly to zero in $H_0^1(\Omega)$. Its gradient energy and mountain-pass level satisfy
\[
\norm{\nabla\widetilde u_c}_2^2\to\ell_0,
\qquad
m_c\to\frac a3\ell_0+\frac b{12}\ell_0^2,
\]
where $\ell_0$ is the positive root of $\ell_0^2=\Sg^3(a+b\ell_0)$ and $\Sg$ is the sharp Sobolev constant. The mountain-pass family asymptotically attains equality in the critical Sobolev inequality, and $c\widetilde\lambda_c\to0$. At a maximum point $x_c$, setting $\varepsilon_c=\norm{\widetilde u_c}_\infty^{-2}$, we have
\[
\varepsilon_c\to0,\qquad
\varepsilon_c^{1/2}\widetilde u_c(x_c+\varepsilon_c y)
\longrightarrow
\left(1+\frac{|y|^2}{3(a+b\ell_0)}\right)^{-1/2}
\quad\text{in }\mathcal D^{1,2}(\R^3).
\]

The existence proof combines minimization in a Pohozaev region with a constrained minimax argument. A concentration-defect estimate accounts for the nonlocal Kirchhoff coefficient, and a mass-preserving path built from a truncated Talenti bubble places the mountain-pass level strictly below the resulting compactness threshold.

\vspace{8pt}

\section{Introduction}
In this paper, we study the existence of two positive solutions for the following Kirchhoff equation:
\begin{equation}\label{problem}
\left\{
\begin{aligned}
&\displaystyle -\left(a + b\int_{\Omega} |\nabla u|^2\,dx\right)\Delta u + \lambda u = u^5 + \mu u^{q-1},\ u>0,\quad \text{in }\Omega,\\[8pt]
&\displaystyle u = 0, \quad \text{on }\partial\Omega,\quad \int_{\Omega} u^2\,dx = c.
\end{aligned}\right.
\end{equation}
where $\Omega \subset \mathbb{R}^3$ is smooth, bounded, star-shaped,fixed $a,b,\mu>0$ and $2<q<6$.The mass $c>0$ is prescribed, whereas the multiplier $\lambda\in\R$ is part of the unknown solution. Throughout the paper, mass denotes the squared $L^2$ norm.

Kirchhoff-type equations originate in elastic-string models whose tension depends on the total deformation \cite{Kirchhoff}. In \eqref{problem}, this dependence couples the pointwise equation to the global gradient energy through $a+b\int_\Omega|\nabla u|^2\dd$. Prescribing the mass makes $\lambda$ an unknown Lagrange multiplier, so both the multiplier and the constrained Palais--Smale sequences must be controlled.

Critical growth creates difficulty: $H_0^1(\Omega)\hookrightarrow L^6(\Omega)$ is not compact. The classical theory combines the Br\'ezis--Nirenberg problem, sharp Sobolev extremals, splitting of nonlinear integrals and concentration-compactness \cite{BrezisLieb,BN,Talenti,LionsLimit,StruweGlobal}. Compactness in $L^2(\Omega)$ preserves the prescribed mass, but does not exclude loss of gradient energy. In a Kirchhoff equation, that loss also changes the diffusion coefficient in the weak-limit equation.

Minimax methods at prescribed norm and natural constraints provide a variational framework for normalized Schr\"odinger equations \cite{BartschSoave,Jeanjean97}. Their development for combined powers gives ground states, mountain-pass solutions and parameter asymptotics in different mass and exponent regimes \cite{JeanjeanLe,SoaveSub,SoaveCrit,WeiWu}. Concentration constructions and the relation between least-energy states and action minimization offer complementary perspectives \cite{PPVV,DeCosterEtAl}. These results distinguish minimization among constrained critical points from global minimization on a mass sphere whose energy may be unbounded below.

For whole-space Kirchhoff equations, constrained minimizers and pure-power normalized critical points were studied in \cite{Ye,ZengZhang}; critical and mixed-power problems were developed in \cite{ChenTang,ZhangHan,LiLuoYang,FengLiuZhang}. The exponents $10/3$ and $14/3$ in dimension three reflect the competition of the lower-order power with the quadratic and quartic gradient terms under mass-preserving dilation. Related work addresses parameter asymptotics and critical growth in other dimensions \cite{LiLi,ZhangZhangZhong}. These whole-space conclusions depend on their respective parameter and mass hypotheses and cannot be transferred directly to a fixed Dirichlet domain.

On bounded domains, prescribed-mass states for scalar equations and systems have been investigated using the Dirichlet spectrum and constrained variational methods \cite{NTV14,NTV19,PV}. The Sobolev-critical semilinear problem has led to several approaches to positive mountain-pass solutions \cite{PVY,SongZou,ChangLiuYan}. Problems with a potential and mixed subcritical powers on large smooth domains form another setting \cite{BartschQiZou}; here we keep $\Omega$ fixed and vary the mass. The precise comparison with the local Schr\"odinger equation is given in Remark~\ref{remark-local}.

Recent bounded-domain Kirchhoff results include pure-power equations and general Sobolev-subcritical nonlinearities \cite{ShenHe,TanSunKhoutir,ZhangBounded,WangChang24}. In particular, the positive local-minimizer result in \cite{ZhangBounded} allows $14/3<p\leq6$, whereas its second-solution result assumes $14/3<p<6$. The critical endpoint also occurs in the sign-changing multiplicity theory of \cite{WangChang}, with a different variational objective. These works do not directly yield two positive solutions for the mixed critical problem \eqref{problem} over the full interval $2<q<6$.

The present paper proves this two-solution result for every sufficiently small mass and determines the different small-mass limits of the two families. The low-energy construction uses the Dirichlet spectral estimate, while the second solution requires a compactness threshold retaining the Kirchhoff interaction with the weak limit. The bounded-sequence construction belongs to the established monotonicity framework \cite{BCJS,Jeanjean99,SongZou}. The Kirchhoff concentration
estimate and the test-path estimate needed here are proved below.

The variational functional associated with \eqref{problem} is
\begin{equation}\label{even-energy}
\begin{split}
I(u)={}&\frac a2\int_\Omega|\nabla u|^2\dd
+\frac b4\left(\int_\Omega|\nabla u|^2\dd\right)^2
-\frac16\int_\Omega|u|^6\dd-\frac\mu q\int_\Omega|u|^q\dd,
\end{split}
\end{equation}
restricted to
\[
S_c=\left\{u\in H_0^1(\Omega):\int_\Omega|u|^2\dd=c\right\}.
\]

\begin{definition}\label{ground-def}
A function $u_c\in S_c$ is a normalized ground state if it is a constrained critical point of $I$ and
\[
I(u_c)=\inf\{I(v):v\in S_c,\ d(I|_{S_c})(v)=0\}.
\]
\end{definition}

For the variational construction preserving positivity, set $u^+=\max\{u,0\}$ and
\begin{equation}\label{positive-sphere}
\Sc=\left\{u\in H_0^1(\Omega):\int_\Omega(u^+)^2\dd=c\right\}.
\end{equation}
For $0<\theta\leq1$, define
\begin{equation}\label{energy}
\begin{split}
E_\theta(u)={}&\frac a2\int_\Omega|\nabla u|^2\dd
+\frac b4\left(\int_\Omega|\nabla u|^2\dd\right)^2
-\frac\theta6\int_\Omega(u^+)^6\dd
-\frac{\theta\mu}{q}\int_\Omega(u^+)^q\dd,
\end{split}
\end{equation}
In particular, $E=E_1$. All these functionals are continuously differentiable on $H_0^1(\Omega)$. For nonnegative functions, $E=I$.

The Pohozaev quantity is
\begin{equation}\label{pohozaev-def}
\begin{split}
P_\theta(u)={}&a\int_\Omega|\nabla u|^2\dd
+b\left(\int_\Omega|\nabla u|^2\dd\right)^2
-\theta\int_\Omega(u^+)^6\dd
-\frac{3\theta\mu(q-2)}{2q}\int_\Omega(u^+)^q\dd,
\end{split}
\end{equation}
In particular, $P=P_1$.
Our minimization region and its energy level are
\begin{equation}\label{region}
\Gc=\{u\in\Sc:P(u)>0\},
\qquad \nu_c=\inf_{u\in\Gc}E(u).
\end{equation}
Positive constrained critical points belong to $\Gc$ by the Pohozaev boundary identity.

Our first result gives the ground state. Let $\varphi>0$ be the first Dirichlet eigenfunction, normalized by
\[
-\Delta\varphi=\lambda_1\varphi,\qquad \varphi\in H_0^1(\Omega),\qquad \norm\varphi_2=1.
\]

\begin{theorem}\label{first-theorem}
Let $\Omega$ be smooth, bounded and star-shaped with respect to the origin and that $a,b,\mu>0$ and $2<q<6$ are fixed. There exists $c_{*} := c_{*}(a,b,\mu,q,\Omega) > 0$, for every $0<c<c_*$, the value $\nu_c$ is attained by a positive solution $(u_c,\lambda_c)$ of \eqref{problem}.  Moreover, $u_c$ is a local minimizer of $I|_{S_c}$. As $c\rightarrow0$,
\begin{equation}\label{first-estimates}
\norm{\nabla u_c}_2^2=O(c),\qquad
0<I(u_c)=\nu_c=O(c),\qquad |\lambda_c|=O(1).
\end{equation}
More precisely,
\begin{equation}\tag{1.7a}\label{ground-asymptotics}
\begin{gathered}
\frac{u_c}{\sqrt c}\longrightarrow\varphi\quad\text{in }H_0^1(\Omega),
\qquad \frac{\norm{\nabla u_c}_2^2}{c}\longrightarrow\lambda_1,\\
\frac{\nu_c}{c}\longrightarrow\frac{a\lambda_1}{2},
\qquad -\lambda_c\longrightarrow a\lambda_1.
\end{gathered}
\end{equation}
\end{theorem}

\begin{theorem}\label{second-theorem}
Under the assumptions of Theorem~\ref{first-theorem}, after decreasing $c_*$ if necessary, every $0<c<c_*$ admits a second positive solution $(\widetilde u_c,\widetilde\lambda_c)$ of \eqref{problem}.
It is obtained at a constrained mountain-pass level $m_c$ and satisfies
\begin{equation}\label{level-order}
0<\nu_c<\kappa_c:=\inf_{\substack{u\in\Sc\\P(u)=0}}E(u)
\leq m_c=I(\widetilde u_c)<\widehat\nu_c,
\end{equation}
where $\widehat\nu_c$ is the auxiliary compactness threshold. As $c\to0$,
\begin{equation}\tag{1.8a}\label{mp-weak-asymptotics}
\begin{gathered}
\widetilde u_c\rightharpoonup0\quad\text{in }H_0^1(\Omega),
\end{gathered}
\end{equation}
\begin{equation}\tag{1.8b}\label{mp-energy-asymptotics}
\begin{gathered}
\norm{\nabla\widetilde u_c}_2^2\longrightarrow\ell_0,\qquad
c\widetilde\lambda_c\longrightarrow0,\qquad
|\widetilde\lambda_c| = O(1),\qquad m_c \longrightarrow \Lambda,
\end{gathered}
\end{equation}
Choose $x_c\in\Omega$ such that
\[
\widetilde u_c(x_c)=\norm{\widetilde u_c}_\infty,
\]
and set
\[
\varepsilon_c:=\norm{\widetilde u_c}_\infty^{-2},\qquad
\Omega_c:=\frac{\Omega-x_c}{\varepsilon_c},\qquad
v_c(y):=\varepsilon_c^{1/2}\widetilde u_c(x_c+\varepsilon_c y)
\quad(y\in\Omega_c).
\]
Extend $v_c$ by zero outside $\Omega_c$. Then
\begin{equation}\tag{1.8c}\label{mp-bubble-asymptotics}
\begin{gathered}
\norm{\widetilde u_c}_\infty\longrightarrow\infty,\qquad
\varepsilon_c\longrightarrow0,\qquad
\frac{\dist(x_c,\partial\Omega)}{\varepsilon_c}\longrightarrow\infty,\\
v_c(y)\longrightarrow
\left(1+\frac{|y|^2}{3(a+b\ell_0)}\right)^{-1/2}
\quad\text{in }\mathcal D^{1,2}(\R^3)
\text{ and in }C^2_{\mathrm{loc}}(\R^3).
\end{gathered}
\end{equation}
where $\ell_0$ and $\Lambda>0$ are given by \eqref{zero-threshold}. 
\end{theorem}

\begin{remark}[ ]\label{remark-local}
Setting $a=1$ and $b=0$ in \eqref{problem} gives the stationary nonlinear Schr\"odinger equation
\[
\left\{
\begin{aligned}
-\Delta u+\lambda u=u^5+\mu u^{q-1}&&\text{in }\Omega,\\
u>0,\qquad u\in H_0^1(\Omega),&&\int_\Omega u^2\dd=c.
\end{aligned}\right.
\]
The variational framework also applies to this local problem. The local two-solution phenomenon is already known: Song and Zou \cite[Theorems~1.2--1.3]{SongZou} obtain a normalized ground state and a positive mountain-pass solution for $\mu>0$, $10/3<q<6$ in dimension three, under their small-mass condition. Results for the pure critical local equation are also available in \cite{PVY,ChangLiuYan}. Relative to the positive-perturbation range of \cite{SongZou}, the spectral estimate above additionally covers $2<q\leq10/3$. The contribution of the present paper is the mixed critical Kirchhoff problem with fixed $b>0$ over the full range $2<q<6$, together with its two small-mass regimes; it is not the first existence of two local NLS states.
\end{remark}

\begin{remark}[ ]\label{remark-method}
In our paper, the construction consists of minimization on $\Gc$, a constrained monotonicity argument and a critical test path. Whole-space approaches use a natural constraint in \cite{BartschSoave} or a perturbed Pohozaev constraint in \cite{LiLuoYang}; the bounded-domain strategy in \cite{WangChang24} uses Morse index information and blow-up analysis, while \cite{ChangLiuYan} combines these tools with subcritical approximation. Here the exponent remains critical, and the Pohozaev boundary identity supplies the estimates needed to pass from almost every $\theta$ to $\theta=1$ in the monotonicity scheme of \cite{BCJS,Jeanjean99,SongZou}. Moreover, an auxiliary-functional strategy is already used by Li, Zhou and Han \cite{LiZhouHan} for a whole-space Kirchhoff equation with a logarithmic perturbation, with an additional parameter condition for the critical second solution. The specific advance here is the matching defect and path estimates for the fixed bounded-domain mixed-power problem, together with spectral absorption for $q\leq10/3$: for fixed $a,b,\mu>0$, only the mass is required to be sufficiently small. No Morse index bound or subcritical approximation is used, and the auxiliary-functional idea itself is not claimed as new.
\end{remark}

The paper is organized as follows. In Section~2 we will give some preliminary results. We prove Theorem~\ref{first-theorem} in Section~3. Section~4 establishes the auxiliary threshold and the bounded-sequence construction. Section~5 constructs the bubble path and proves Theorem~\ref{second-theorem}.

\section{Preliminaries}\label{section-two}
Let $\Omega\subset\R^3$ be a bounded connected domain with boundary of class $C^{2,\eta}$, for some $0<\eta<1$. We assume that $0\in\Omega$ and that $\Omega$ is star-shaped with respect to the origin:
\begin{equation}\label{star}
x\cdot\nu(x)\geq0\qquad (x\in\partial\Omega),
\end{equation}
where $\nu$ is the outward unit normal.
For $1 \le r < \infty$, let $L^r(\Omega)$ denote the usual Lebesgue space endowed with the norm
\[
\lVert u \rVert_r := \left( \int_{\Omega} |u|^r \, dx \right)^{1/r}.
\]
Let $\lambda_1=\displaystyle\inf_{\substack{u\in H_0^1(\Omega)\\u\not\equiv 0}}\frac{\lVert\nabla u\rVert_2^2}{\lVert u\rVert_2^2}>0$ denote the first Dirichlet eigenvalue of $-\Delta$, and
\begin{equation}\label{first-eigenvalue}
\lVert\nabla u\rVert_2^2 \ge \lambda_1 \lVert u\rVert_2^2.
\end{equation}
and let $\mathcal{S}$ be the Sobolev best constant of $\mathcal{D}^{1,2}(\mathbb R^3) \hookrightarrow L^{2^*}(\mathbb R^3)$,
\[
\Sg=\inf_{v\in\mathcal D^{1,2}(\R^3)\setminus\{0\}}
\frac{\int_{\R^3}|\nabla v|^2\dd}{\left(\int_{\R^3}|v|^6\dd\right)^{1/3}}.
\]
Interpolation and Poincar\'e's inequality imply, for $u\in\Sc$,
\begin{equation}\label{interpolation}
\int_\Omega(u^+)^q\dd
\leq\Sg^{-3(q-2)/4}c^{(6-q)/4}\norm{\nabla u}_2^{3(q-2)/2}.
\end{equation}

\begin{lemma}\label{constraint-lemma}
The set $\Sc$ is a closed regular $C^1$ hypersurface of $H_0^1(\Omega)$, and
\[
T_u\Sc=\left\{\varphi\in H_0^1(\Omega):\int_\Omega u^+\varphi\dd=0\right\}.
\]
If $J\in C^1(H_0^1(\Omega),\R)$ and a bounded sequence $u_n\in\Sc$ satisfies $d(J|_{\Sc})(u_n)\to0$, there exist real numbers $\lambda_n$ such that
\begin{equation}\label{multiplier-residual}
J'(u_n)+\lambda_nu_n^+\longrightarrow0\quad\text{in }H^{-1}(\Omega).
\end{equation}
\end{lemma}
\begin{proof}
For $M(u)=\frac12\norm{u^+}_2^2$, we have
\[
M'(u)[\varphi]=\int_\Omega u^+\varphi\dd,\qquad M'(u)[u]=c>0\quad(u\in\Sc).
\]
Continuity of $u\mapsto u^+$ on $L^2$ gives closedness. Put
\[
\Pi_n\varphi=\varphi-\frac{\int_\Omega u_n^+\varphi\dd}{c}u_n
\in T_{u_n}\Sc,\qquad
\lambda_n=-\frac{J'(u_n)[u_n]}c.
\]
Then
\[
\norm{\nabla\Pi_n\varphi}_2
\leq\left(1+\frac{\norm{\nabla u_n}_2}{\sqrt{\lambda_1c}}\right)\norm{\nabla\varphi}_2,
\quad
\langle J'(u_n)+\lambda_n u_n^+,\varphi\rangle = J'(u_n)[\Pi_n\varphi] = o(1)\lVert\nabla\varphi\rVert_2.
\]
\end{proof}

\begin{lemma}\label{ekeland-lemma}
Let $\rho>0$ and suppose that
\[
X_c=\{u\in\Sc:\norm{\nabla u}_2^2\leq\rho/2\}\subset\Gc.
\]
Let $J\in C^1(H_0^1(\Omega),\R)$ be bounded below on $X_c$. If
\[
\inf_{X_c}J=\inf_{\Gc}J
\]
and every minimizing sequence in $X_c$ eventually satisfies $\norm{\nabla u_n}_2^2<\rho/4$, then this infimum admits a bounded constrained Palais--Smale sequence on $\Sc$.
\end{lemma}
\begin{proof}
The set $X_c$ is complete. Ekeland's principle \cite{Ekeland} gives
\[
J(u_n)\to\inf_{X_c}J,\quad
J(v)\geq J(u_n)-n^{-1}\norm{\nabla(v-u_n)}_2\quad(v\in X_c).
\]
For $\varphi\in T_{u_n}\Sc$, the curve
\[
\eta_n(t)=\frac{\sqrt{c}\,(u_n+t\varphi)}{\norm{(u_n+t\varphi)^+}_2}
\]
satisfies $\eta_n(0)=u_n$, $\eta_n'(0)=\varphi$, and $\eta_n(t)\in X_c$ for small $|t|$. Consequently,
\[
|J'(u_n)[\varphi]|\leq n^{-1}\norm{\nabla\varphi}_2. \qedhere
\]
\end{proof}

\begin{lemma}\label{regularity-lemma}
Suppose that $K>0$, $\lambda\in\R$ and $0<\theta\leq1$. A weak solution $u\in H_0^1(\Omega)$ of
\begin{equation}\label{frozen-equation-general}
-K\Delta u+\lambda u=\theta|u|^4u+\theta\mu|u|^{q-2}u
\end{equation}
belongs to $W^{2,p}(\Omega)$ for every finite $p$, and satisfies
\begin{equation}\label{boundary-identity}
\begin{split}
K\norm{\nabla u}_2^2-\theta\int_\Omega|u|^6\dd
-\frac{3\theta\mu(q-2)}{2q}\int_\Omega|u|^q\dd
=\frac K2\int_{\partial\Omega}(x\cdot\nu)|\partial_\nu u|^2\,dS\geq0.
\end{split}
\end{equation}
If $u\geq0$ and $u\not\equiv0$, then $u>0$ in $\Omega$ and the last inequality is strict.
\end{lemma}
\begin{proof}
Write $-\Delta u=Vu$, where
\[
V=K^{-1}\big(\theta|u|^4+\theta\mu|u|^{q-2}-\lambda\big)
\in L^{3/2}(\Omega).
\]
For $s\geq1$, set $u_L=\min\{|u|,L\}$ and $v_L=uu_L^{s-1}$.
Testing with $uu_L^{2s-2}$ gives
\[
\Sg\norm{v_L}_6^2\leq\norm{\nabla v_L}_2^2
\leq s^2\int_\Omega|V|v_L^2\dd
\leq s^2\norm{V\chi_{\{|V|>M\}}}_{3/2}\norm{v_L}_6^2+s^2M\norm{v_L}_2^2.
\]
Choose $M=M_s$ with $s^2\norm{V\chi_{\{|V|>M_s\}}}_{3/2}\leq\Sg/2$. Then
\[
\norm{v_L}_6^2\leq\frac{2s^2M_s}{\Sg}\norm{v_L}_2^2,
\qquad
u\in L^{2s}\Longrightarrow u\in L^{6s}\quad(L\to\infty).
\]
Starting with $u\in L^6$ and iterating yields $u\in L^p$ for every finite $p$.
Dirichlet regularity \cite{GT} gives
\[
u\in\bigcap_{p<\infty}W^{2,p}(\Omega)\subset C^1(\overline\Omega),\qquad
\Delta u\in L^\infty(\Omega).
\]

Testing the equation with $u$ gives
\[
K\norm{\nabla u}_2^2+\lambda\norm u_2^2
=\theta\int_\Omega|u|^6\dd+\theta\mu\int_\Omega|u|^q\dd.
\]
Using the Pohozaev identity \cite[Theorem~B.1]{Willem},
\[
\begin{split}
\frac K2\norm{\nabla u}_2^2+\frac{3\lambda}{2}\norm u_2^2
-\frac\theta2\int_\Omega|u|^6\dd
-\frac{3\theta\mu}{q}\int_\Omega|u|^q\dd
+\frac K2\int_{\partial\Omega}(x\cdot\nu)|\partial_\nu u|^2\,dS=0.
\end{split}
\]
Eliminating the mass term proves \eqref{boundary-identity}. For a nonzero nonnegative solution, the strong maximum principle and Hopf's lemma give $u>0$ in $\Omega$ and $\partial_\nu u<0$ on $\partial\Omega$. By \eqref{star} and
\[
\int_{\partial\Omega}x\cdot\nu\,dS=3|\Omega|>0,
\]
the boundary integral is positive.
\end{proof}

Extending functions by zero outside $\Omega$, for $0\leq u\in S_c$ and $t\geq1$, we set
\begin{equation}\label{mass-dilation}
\begin{gathered}
u^t(x):=t^{3/2}u(tx)\in S_c
\end{gathered}
\end{equation}
Note that
\[
I(u^t) = \frac{a}{2} t^2\|\nabla u\|_2^2 + \frac{b}{4} t^4\left(\|\nabla u\|_2^2\right)^2 - \frac{1}{6} t^6 \int_\Omega (u^+)^6 dx - \frac{\mu}{q} t^{\frac{3(q-2)}{2}} \int_\Omega (u^+)^q dx \to -\infty.
\]

\section{The positive normalized ground state}\label{section-three}
The proof has two parts. We first obtain a positive energy barrier that is uniform for small mass. We then compute the entire concentration defect of a bounded Palais--Smale sequence.

\begin{proposition}\label{geometry-prop}
For every fixed $2<q<6$, there are $\bar c>0$ and $\rho>0$ such that, whenever $0<c<\bar c$ and $0<\theta\leq1$,
\begin{align}
P_\theta(u)\geq0&\quad\Longrightarrow\quad
E_\theta(u)\geq\frac a6\norm{\nabla u}_2^2
&& (u\in\Sc),\label{coercivity}\\
P(u)\leq0&\quad\Longrightarrow\quad
\norm{\nabla u}_2^2\geq\rho
&& (u\in\Sc).\label{gradient-barrier}
\end{align}
The sets $\Gc$ and $\{u\in\Sc:P(u)=0\}$ are nonempty, and
\begin{equation}\label{geometry-levels}
\frac{a\lambda_1}{6}c\leq\nu_c\leq Cc,
\qquad \kappa_c\geq\frac{a\rho}{6}>0.
\end{equation}
where constant $C$ independent of small $c$.
For $q\geq14/3$, \eqref{coercivity} can be replaced by
\[
E_\theta(u)\geq\frac a4\norm{\nabla u}_2^2
\]
without a small-mass restriction for that implication.
\end{proposition}
\begin{proof}The proof relies on the coercivity analysis and direct subtraction identity for $E_\theta$ and $P_\theta$, We show \eqref{coercivity}--\eqref{geometry-levels} respective.

\textit{Proof to \eqref{coercivity}.}
We split into two cases according to the range of $q$.

\textbf{Case I: $2<q<14/3$.}
Using  \eqref{energy} and \eqref{pohozaev-def}, we have
\begin{equation}\label{energy-sixth}
E_\theta(u)-\frac16P_\theta(u)
=\frac a3\norm{\nabla u}_2^2+\frac b{12}\norm{\nabla u}_2^4
-\frac{\theta\mu(6-q)}{4q}\int_\Omega(u^+)^q\dd.
\end{equation}
Put $t=\norm{\nabla u}_2^2$ and $K_q=\frac{\mu(6-q)}{4q}\Sg^{-3(q-2)/4}$, reduces the proof to the uniform absorption estimate
\begin{equation}\label{absorption}
\frac{\mu(6-q)}{4q}\int_\Omega(u^+)^q\dd
\leq K_qc^{(6-q)/4}t^{3(q-2)/4}\leq\frac a6t+\frac b{24}t^2
\qquad (u\in\Sc).
\end{equation}

When $2<q<10/3$, the exponent $3(q-2)/4<1$. Using  \eqref{first-eigenvalue} and \eqref{interpolation}, we have
\[
K_qc^{(6-q)/4}t^{3(q-2)/4}
\leq K_q\lambda_1^{(3q-10)/4}c^{(q-2)/2}t\leq\frac a6t.
\]

At $q=10/3$, the exponent $3(q-2)/4=1$, H\"older and Sobolev give
\begin{equation}\label{critical-ten}
\begin{split}
\int_\Omega(u^+)^{10/3}\dd
&\leq\left(\int_\Omega(u^+)^2\dd\right)^{2/3}
\left(\int_\Omega(u^+)^6\dd\right)^{1/3}\leq\Sg^{-1}c^{2/3}t.
\end{split}
\end{equation}
implying that
\[
K_qc^{2/3}t\leq\frac a6t.
\]
Thus \eqref{absorption} holds after decreasing $\bar c$.

When $10/3<q<14/3$, the exponent $1<3(q-2)/4<2$, for  $t$ we have
\[
t^{\frac{3(q-2)}{4}} \le
\begin{cases}
t, & 0 < t \le 1, \\
t^2, & t \ge 1.
\end{cases}
\]
implying that
\[
 K_qc^{(6-q)/4}t^{3(q-2)/4}\leq\frac a6t+\frac b{24}t^2
\]

It follows from \eqref{energy-sixth} and \eqref{absorption} that
\begin{equation}\label{lower-coercivity}
P_\theta(u)\geq0\quad\Longrightarrow\quad
E_\theta(u)\geq\frac a6\norm{\nabla u}_2^2
+\frac b{24}\norm{\nabla u}_2^4
\end{equation}
for all $0<\theta\leq1$.

\textbf{Case II: $14/3\leq q<6$.}
At $q=14/3$, we have
\begin{equation}\label{endpoint-fourteen}
E_\theta(u)-\frac14P_\theta(u)
=\frac a4\norm{\nabla u}_2^2+\frac\theta{12}\int_\Omega(u^+)^6\dd.
\end{equation}
For $14/3<q<6$, cancelling the lower-order integral, we obtain
\begin{equation}\label{upper-coercivity-identity}
\begin{split}
E_\theta(u)-\frac{2}{3(q-2)}P_\theta(u)
={}&a\left(\frac12-\frac{2}{3(q-2)}\right)\norm{\nabla u}_2^2\\
&+b\left(\frac14-\frac{2}{3(q-2)}\right)\norm{\nabla u}_2^4\\
&+\theta\left(\frac{2}{3(q-2)}-\frac16\right)
\int_\Omega(u^+)^6\dd.
\end{split}
\end{equation}
All coefficients shown are positive, and
\[
P_\theta(u)\geq0\quad\Longrightarrow\quad E_\theta(u)\geq\frac a4t.
\]
Together with \eqref{endpoint-fourteen}, this proves \eqref{coercivity} .

\textit{Proof to \eqref{gradient-barrier}.}
If $P(u)\leq0$, \eqref{interpolation} gives
\begin{equation}\label{barrier-contradiction}
\begin{split}
a+b\norm{\nabla u}_2^2
\leq{}&\Sg^{-3}\norm{\nabla u}_2^4\\
&+\frac{3\mu(q-2)}{2q}\Sg^{-3(q-2)/4}
c^{(6-q)/4}\big(\norm{\nabla u}_2^2\big)^{(3q-10)/4}.
\end{split}
\end{equation}
Choose $0<\rho\leq1$ with $\Sg^{-3}\rho^2\leq a/4$.
Using  \eqref{first-eigenvalue} , we have
\[
c^{(6-q)/4}\big(\norm{\nabla u}_2^2\big)^{(3q-10)/4}\leq
\begin{cases}
\lambda_1^{(3q-10)/4}c^{(q-2)/2},&q<10/3,\\
c^{2/3},&q=10/3,\\
c^{(6-q)/4},&q>10/3.
\end{cases}
\]
Decreasing $\bar c$ makes this bound at most $a/4$. Hence
\[
\norm{\nabla u}_2^2<\rho,P(u)\leq0\quad\Longrightarrow\quad a\leq a+b\norm{\nabla u}_2^2\leq\frac a2
\]
Then \eqref{barrier-contradiction} is impossible when $\norm{\nabla u}_2^2<\rho$, proving \eqref{gradient-barrier}.

\textit{Proof to \eqref{geometry-levels}.}
Take $z_c=\sqrt c\,\varphi$. Since $q/2>1$,
\begin{align*}
P(z_c)=ac\norm{\nabla\varphi}_2^2+bc^2\norm{\nabla\varphi}_2^4
-c^3\int_\Omega\varphi^6\dd-\frac{3\mu(q-2)}{2q}c^{q/2}\int_\Omega\varphi^q\dd>0,
\end{align*}
\[
E(z_c)\le\frac a2c\norm{\nabla\varphi}_2^2+\frac b4c^2\norm{\nabla\varphi}_2^4.
\]
Thus $\Gc\ne\varnothing$ and, by \eqref{coercivity},
\[
\frac{a\lambda_1}6c\leq\inf_{\Gc}E\leq E(z_c)\leq Cc.
\]
Moreover,
\[
P(z_c^t)=at^2\norm{\nabla z_c}_2^2+bt^4\norm{\nabla z_c}_2^4-t^6 \int_{\Omega} z_c^6 \,dx-\frac{3\mu(q-2)}{2q} t^{\frac{3(q-2)}{2}} \int_{\Omega} z_c^q \,dx
 \longrightarrow-\infty.
\]
Continuity gives $P(z_c^{t_c})=0$ for some $t_c>1$.
On $\{P=0\}\cap\Sc$, \eqref{coercivity} and \eqref{gradient-barrier} give $E\geq a\rho/6$, completing the proof.
\end{proof}

\begin{lemma}\label{defect-lemma}
Fix $0<c<\bar c$ and $0<\theta\leq1$. Suppose that $u_n\in\Sc$ is bounded, $E_\theta(u_n)\to d$, and $d(E_\theta|_{\Sc})(u_n)\to0$. After passage to a subsequence, there exist $u\in\Sc$, $u>0$, $\lambda\in\R$, and $\ell\geq0$ such that
\begin{equation}\label{weak-limit}
u_n\rightharpoonup u\quad\text{in }H_0^1(\Omega),\qquad
u_n\to u\quad\text{in }L^p(\Omega),\quad 1\leq p<6,
\end{equation}
\begin{equation}\label{gradient-defect}
\norm{\nabla u_n}_2^2\longrightarrow\norm{\nabla u}_2^2+\ell.
\end{equation}
The weak limit solves
\begin{equation}\label{frozen-limit}
-\big[a+b(\norm{\nabla u}_2^2+\ell)\big]\Delta u+\lambda u
=\theta u^5+\theta\mu u^{q-1}.
\end{equation}
Furthermore,
\begin{equation}\label{defect-energy}
d=E_\theta(u)+\frac{a+b\norm{\nabla u}_2^2}{3}\ell
+\frac b{12}\ell^2,
\end{equation}
and
\begin{equation}\label{defect-lower}
d\geq\frac a3\ell+\frac b{12}\ell^2+\frac a6\norm{\nabla u}_2^2.
\end{equation}
If $\ell>0$, then
\begin{equation}\label{defect-size}
\ell^2\geq\frac{\Sg^3}{\theta}
\big[a+b\norm{\nabla u}_2^2+b\ell\big].
\end{equation}
For $q\geq14/3$, \eqref{defect-lower} can be replaced by
\[
d\geq\frac a3\ell+\frac b{12}\ell^2+\frac a4\norm{\nabla u}_2^2
\]
\end{lemma}
\begin{proof}
\textit{Step 1: }
Lemma~\ref{constraint-lemma} gives $r_n\to0$ in $H^{-1}$ and
\begin{equation}\label{ps-equation}
-\big(a+b\norm{\nabla u_n}_2^2\big)\Delta u_n+\lambda_nu_n^+
=\theta(u_n^+)^5+\theta\mu(u_n^+)^{q-1}+r_n.
\end{equation}
Testing with $u_n^-:=\max\{-u_n,0\}$ and with $u_n$, respectively,
\[
-\big(a+b\norm{\nabla u_n}_2^2\big)\norm{\nabla u_n^-}_2^2
=\langle r_n,u_n^-\rangle.
\]
\begin{equation}\label{radial-ps}
\begin{split}
\big(a+b\norm{\nabla u_n}_2^2\big)\norm{\nabla u_n}_2^2+\lambda_nc
=\theta\int_\Omega(u_n^+)^6\dd
+\theta\mu\int_\Omega(u_n^+)^q\dd+o(1).
\end{split}
\end{equation}
Consequently,
\[
\norm{\nabla u_n^-}_2\leq a^{-1}\norm{r_n}_{H^{-1}}\to0,\qquad
\sup_n|\lambda_n|<\infty,\qquad\lambda_n\to\lambda
\]

By \eqref{weak-limit} and convergence almost everywhere,we have
\[
\int_\Omega u^2\dd=\lim_{n\to\infty}\int_\Omega(u_n^+)^2\dd=c.
\]
Thus $u\not\equiv0$. Put $w_n=u_n-u$. Using the Br\'ezis--Lieb lemma \cite{BrezisLieb} ,we deduce that
\[
\norm{\nabla u_n}_2^2
=\norm{\nabla u}_2^2+\norm{\nabla w_n}_2^2+o(1).
\]
Taking a further subsequence, let $\norm{\nabla w_n}_2^2\to\ell\geq0$ and $\int_\Omega|w_n|^6\dd\to D\geq0$. The coefficients in \eqref{ps-equation} converge to
\[
K:=a+b\big(\norm{\nabla u}_2^2+\ell\big)>0.
\]

Using the Br\'ezis--Lieb lemma again, together with $u_n^-\to0$ in $L^6$, gives
\begin{equation}\label{bl-splitting}
\int_\Omega(u_n^+)^6\dd=\int_\Omega u^6\dd+D+o(1),
\qquad
\int_\Omega(u_n^+)^q\dd=\int_\Omega u^q\dd+o(1).
\end{equation}
Subtracting the identities,
\[
\left\{\begin{aligned}
K\big(\norm{\nabla u}_2^2+\ell\big)+\lambda c
&=\theta\int_\Omega u^6\dd+\theta D+\theta\mu\int_\Omega u^q\dd,\\
K\norm{\nabla u}_2^2+\lambda c
&=\theta\int_\Omega u^6\dd+\theta\mu\int_\Omega u^q\dd.
\end{aligned}\right.
\]
We obtain
\begin{equation}\label{defect-equation}
K\ell=\theta D.
\end{equation}

If $\ell>0$, Sobolev's inequality for $w_n$ gives $\Sg D^{1/3}\leq\ell$. Together with \eqref{defect-equation}, this yields
\[
 \ell^2\ge\frac{\Sg^3}{\theta}\big(a+b\norm{\nabla u}_2^2+b\ell\big),
\]
which proves \eqref{defect-size}.

Also,
\[
\norm{\nabla u_n}_2^4=\norm{\nabla u}_2^4+2\norm{\nabla u}_2^2\ell+\ell^2+o(1).
\]
Using \eqref{bl-splitting} and \eqref{defect-equation}, yields
\begin{align*}
d-E_\theta(u)
&=\frac a2\ell+\frac b2\norm{\nabla u}_2^2\ell+\frac b4\ell^2-\frac\theta6D\\
&=\frac{a+b\norm{\nabla u}_2^2}{3}\ell+\frac b{12}\ell^2.
\end{align*}
This is \eqref{defect-energy}.

\textit{Step 2: } By \eqref{boundary-identity},set
\[
R_\theta:=K\norm{\nabla u}_2^2-\theta\int_\Omega u^6\dd
-\frac{3\theta\mu(q-2)}{2q}\int_\Omega u^q\dd\geq0.
\]

For $2<q<14/3$, substituting $\theta\int_\Omega u^6\dd$ into \eqref{defect-energy}, we obtain
\begin{equation}\label{frozen-sixth}
d=\frac16R_\theta+\frac a3(\norm{\nabla u}_2^2+\ell)+\frac b{12}(\norm{\nabla u}_2^2+\ell)^2
-\frac{\theta\mu(6-q)}{4q}\int_\Omega u^q\dd.
\end{equation}
By using \eqref{absorption}, one gets
\[
d\geq\frac a3\ell+\frac b{12}\ell^2
+\frac a6\norm{\nabla u}_2^2+\frac b{24}\norm{\nabla u}_2^4+\frac b6\norm{\nabla u}_2^2\ell,
\]
which implies \eqref{defect-lower}.

For $14/3\leq q<6$, substituting $\frac{\theta\mu}{q}\int_\Omega u^q\dd\geq0$ into \eqref{defect-energy}, we obtain
\begin{equation}\label{frozen-upper}
\begin{split}
d={}&\frac{2R_\theta}{3(q-2)}
+a\left(\frac12-\frac{2}{3(q-2)}\right)\norm{\nabla u}_2^2
+b\left(\frac14-\frac{2}{3(q-2)}\right)\norm{\nabla u}_2^4\\
&+\theta\left(\frac{2}{3(q-2)}-\frac16\right)\int_\Omega u^6\dd
+\frac a3\ell+\frac b{12}\ell^2
+b\left(\frac13-\frac{2}{3(q-2)}\right)\norm{\nabla u}_2^2\ell.
\end{split}
\end{equation}
At $q=14/3$, we obtain
\[
d=\frac14R_\theta+\frac a4\norm{\nabla u}_2^2+\frac\theta{12}\int_\Omega u^6\dd
+\frac a3\ell+\frac b{12}\ell^2+\frac b{12}\norm{\nabla u}_2^2\ell.
\]
For $14/3<q<6$, all terms in \eqref{frozen-upper} are nonnegative and the coefficient of $\norm{\nabla u}_2^2$ is at least $a/4$.
\end{proof}

Define
\begin{equation}\label{zero-threshold}
\ell_0=\frac{b\Sg^3+\sqrt{b^2\Sg^6+4a\Sg^3}}2,
\qquad
\Lambda=\frac a3\ell_0+\frac b{12}\ell_0^2.
\end{equation}

\begin{corollary}\label{compact-zero}
For $0<c<\bar c$ and fixed $0<\theta\leq1$, a bounded constrained Palais--Smale sequence for $E_\theta$ at a level $d<\Lambda$ has a strongly convergent subsequence in $H_0^1(\Omega)$.
\end{corollary}
\begin{proof}
If $\ell>0$, \eqref{defect-size} and $\theta\leq1$ imply
\[
\ell^2\geq\Sg^3(a+b\ell)\Longrightarrow\ell\geq\ell_0
\Longrightarrow d\geq\frac a3\ell+\frac b{12}\ell^2\geq\Lambda.
\]
Hence $\ell=0$, and \eqref{weak-limit} gives strong convergence.
\end{proof}

\begin{proof}[Proof of Theorem~\ref{first-theorem}]
For a minimizing sequence $z_n\in\Gc$, \eqref{coercivity}--\eqref{geometry-levels} give eventually
\[
E(z_n)\leq2Cc,\qquad \norm{\nabla z_n}_2^2\leq\frac{12C}{a}c<\frac\rho4,
\]
where $c$ is chosen sufficiently small for the strict inequality. By \eqref{gradient-barrier},
\[
X_c=\{u\in\Sc:\norm{\nabla u}_2^2\leq\rho/2\}\subset\Gc,
\qquad \inf_{X_c}E=\nu_c.
\]
Every minimizing sequence in $X_c$ satisfies the same strict bound.
Lemma~\ref{ekeland-lemma} provides a bounded constrained Palais--Smale sequence at $\nu_c$.
For $c$ smaller if necessary, $\nu_c\leq Cc<\Lambda$; Corollary~\ref{compact-zero} gives
\[
u_n\to u_c\text{ in }H_0^1(\Omega),\qquad E(u_c)=\nu_c,\qquad
\norm{\nabla u_c}_2^2<\rho/4,\qquad P(u_c)>0.
\]
By Lagrange multiplier principle, $u_c$ satisfies
\[
-\left(a+b\int_\Omega|\nabla u_c|^2\dd\right)\Delta u_c + \lambda_c u_c^+ = |u_c^+|^{4}u_c^+ + \mu |u_c^+|^{q-2}u_c^+ \quad \text{in } \Omega,
\]
for some $\lambda_c$. Testing with $u_c^-$ gives $u_c^-=0$; Lemma~\ref{regularity-lemma} and strong maximum principle gives $u_c>0$. Thus $(u_c,\lambda_c)$ solves \eqref{problem}.

Next, we show $u_c$ is a normalized ground state solution.
Since $u_c$ is positive, $E(u_c) = I(u_c)$. For $v\in S_c$, define
\[
Q(v)=a\norm{\nabla v}_2^2+b\norm{\nabla v}_2^4
-\int_\Omega|v|^6\dd
-\frac{3\mu(q-2)}{2q}\int_\Omega|v|^q\dd.
\]
Since $Q$ is continuous and $Q(u_c)>0$, so it is positive for all $v\in S_c$ sufficiently close to $u_c$. For such $v$, the Sobolev chain rule gives $|v|\in\Sc$ and $\norm{\nabla|v|}_2=\norm{\nabla v}_2$. Consequently, $|v|\in\Gc$ and
\[
P(|v|)=Q(v)>0\Longrightarrow I(v)=E(|v|)\geq\nu_c.
\]
If $v\in S_c$ is any constrained critical point, \eqref{boundary-identity} gives $Q(v)\geq0$. Therefore
\[
I(v)=E(|v|)\geq
\begin{cases}
\nu_c,&Q(v)>0,\\
\kappa_c\geq a\rho/6>\nu_c,&Q(v)=0,
\end{cases}
\]
where the last strict inequality follows by taking $Cc<a\rho/6$.This proves $u_c$ is a normalized ground state solution to \eqref{problem}.

Finally, \eqref{coercivity} gives $\norm{\nabla u_c}_2^2=O(c)$. Sobolev's inequality and \eqref{interpolation} imply
\[
\int_\Omega u_c^6\dd=O(c^3),\qquad
\int_\Omega u_c^q\dd=O(c^{q/2}).
\]
Finally, testing \eqref{problem} with $u_c$ gives
\[
\lambda_cc=\int_\Omega u_c^6\dd+\mu\int_\Omega u_c^q\dd
-\big(a+b\norm{\nabla u_c}_2^2\big)\norm{\nabla u_c}_2^2=O(c).
\]
Hence $|\lambda_c|=O(1)$.

Since $\sqrt c\,\varphi\in\Gc$ for small $c$, the preceding estimates give
\[
\frac a2\norm{\nabla u_c}_2^2+o(c)=\nu_c
\leq I(\sqrt c\,\varphi)=\frac{a\lambda_1}{2}c+o(c).
\]
Together with $\norm{\nabla u_c}_2^2\geq\lambda_1c$, this yields
\[
\frac{\norm{\nabla u_c}_2^2}{c}\longrightarrow\lambda_1,
\qquad\frac{\nu_c}{c}\longrightarrow\frac{a\lambda_1}{2}.
\]
Now $u_c/\sqrt c\geq0$ has unit $L^2$ norm and its Rayleigh quotient tends to $\lambda_1$. Compactness in $L^2$, weak lower semicontinuity and simplicity of $\lambda_1$ imply that every weakly convergent subsequence has limit $\varphi$. Convergence of the gradient norms then gives
\[
\frac{u_c}{\sqrt c}\longrightarrow\varphi\quad\text{in }H_0^1(\Omega).
\]
Finally, dividing the tested equation by $c$ gives
\[
\lambda_c=-a\frac{\norm{\nabla u_c}_2^2}{c}+o(1)
\longrightarrow-a\lambda_1,
\]
which proves \eqref{ground-asymptotics}. The proof is complete.
\end{proof}

\section{Bounded Palais--Smale sequences and an auxiliary threshold}\label{section-four}
We now refine Corollary~\ref{compact-zero}. The concentration energy depends on the gradient norm of the weak limit through the coefficient in \eqref{frozen-limit}. An auxiliary functional records precisely this dependence. Its minimizer will later serve as the starting point of the bubble path.

\begin{lemma}\label{bubble-cost-lemma}
For $t=\norm{\nabla u}_2^2\geq0$, define
\begin{equation}\label{ell-function}
\begin{aligned}
\ell(t)=\frac{b\Sg^3+\sqrt{b^2\Sg^6+4(a+bt)\Sg^3}}2,
\qquad \ell(t)^2=\Sg^3[a+bt+b\ell(t)],
\end{aligned}
\end{equation}
and
\begin{equation}\label{cost-function}
T(t)=\frac{a+bt}{3}\ell(t)+\frac b{12}\ell(t)^2.
\end{equation}
Then
\begin{equation}\label{bubble-polynomial-max}
T(t)=\max_{s\geq0}\left\{\frac{a+bt}2\Sg^{3/2}s^2
+\frac b4\Sg^3s^4-\frac16\Sg^{3/2}s^6\right\}.
\end{equation}
The maximizer is unique and positive. Moreover,
\begin{equation}\label{cost-derivative}
T\in C^\infty([0,\infty)),\qquad T(0)=\Lambda,\qquad 2T'(t)=b\ell(t)>0.
\end{equation}
\end{lemma}
\begin{proof}
Set $y=\Sg^{3/2}s^2$ and
$f_t(y)=\frac{a+bt}2y+\frac b4y^2-\frac{y^3}{6\Sg^3}$.
Then
\[
f_t'(y)=0\Longleftrightarrow y^2-b\Sg^3y-(a+bt)\Sg^3=0.
\]
The unique positive root is $\ell(t)$; $f_t'$ changes from positive to negative there.
Hence
\[
\max_{y\geq0}f_t(y)=f_t(\ell(t))=T(t).
\]
Thus, we obtain\eqref{cost-function}, prove \eqref{bubble-polynomial-max} and uniqueness.
Moreover,
\[
T'(t)=\frac b2\ell(t).
\]
At $t=0$, \eqref{ell-function} gives $\ell(0)=\ell_0$, and \eqref{cost-function} gives $T(0)=\Lambda$. The proof is complete.
\end{proof}

Define
\begin{equation}\label{auxiliary-functional}
F(u)=E(u)+T(\norm{\nabla u}_2^2),
\qquad \widehat\nu_c=\inf_{u\in\Gc}F(u).
\end{equation}
By Proposition~\ref{geometry-prop} and $T\geq\Lambda$,
\begin{equation}\label{auxiliary-bounds}
F(u)\geq\Lambda+\frac a6\norm{\nabla u}_2^2\quad(u\in\Gc),\qquad
\Lambda+\frac{a\lambda_1}6c\leq\widehat\nu_c\leq\Lambda+Cc.
\end{equation}
For the upper bound, use $z_c=\sqrt c\,\varphi$ from Proposition~\ref{geometry-prop} and
\[
T(c\norm{\nabla\varphi}_2^2)-T(0)\leq c\norm{\nabla\varphi}_2^2\max_{0\leq t\leq\norm{\nabla\varphi}_2^2}T'(t)\qquad(c\leq1).
\]
Enlarge $C\geq1$ so that both \eqref{geometry-levels} and \eqref{auxiliary-bounds} hold.

\begin{proposition}\label{auxiliary-minimum}
For sufficiently small $c>0$, $\widehat\nu_c$ is attained by a positive constrained critical point $\widehat u_c$ of $F$, with
\begin{equation}\label{auxiliary-location}
\norm{\nabla\widehat u_c}_2^2<\rho/4,
\qquad P(\widehat u_c)>0,
\qquad 0<E(\widehat u_c)\leq Cc<\frac{a\rho}{12}.
\end{equation}
For some $\widehat\lambda_c\in\R$, its equation is
\begin{equation}\label{auxiliary-equation}
\begin{split}
-\Big[a+b\norm{\nabla\widehat u_c}_2^2
+b\ell(\norm{\nabla\widehat u_c}_2^2)\Big]\Delta\widehat u_c
+\widehat\lambda_c\widehat u_c
=\widehat u_c^5+\mu\widehat u_c^{q-1}.
\end{split}
\end{equation}
In particular, $\widehat u_c\in C^1(\overline\Omega)$ and $\Delta\widehat u_c\in L^\infty(\Omega)$.
\end{proposition}
\begin{proof}
\textit{Step 1: }
Let $z_n\in\Gc$ minimize $F$. By \eqref{auxiliary-bounds}, eventually
\[
\frac a6\norm{\nabla z_n}_2^2\leq F(z_n)-\Lambda\leq2Cc.
\qquad \norm{\nabla z_n}_2^2\leq\frac{12C}a c<\rho/4.
\]
Choose $c$ small enough for this strict bound. As in Theorem~\ref{first-theorem},
\[
X_c\subset\Gc,\qquad\inf_{X_c}F=\widehat\nu_c,
\]
and Lemma~\ref{ekeland-lemma} gives a bounded constrained Palais--Smale sequence satisfying eventually
\begin{equation}\label{auxiliary-ps-bound}
F(u_n)\to\widehat\nu_c,
\qquad \norm{\nabla u_n}_2^2\leq\frac{12C}{a}c.
\end{equation}

\textit{Step 2:}
By \eqref{cost-derivative},
\begin{equation}\label{F-derivative}
\begin{split}
F'(u)[\varphi]={}&
\Big[a+b\norm{\nabla u}_2^2+b\ell(\norm{\nabla u}_2^2)\Big]
\int_\Omega\nabla u\cdot\nabla\varphi\dd\\
&-\int_\Omega(u^+)^5\varphi\dd
-\mu\int_\Omega(u^+)^{q-1}\varphi\dd.
\end{split}
\end{equation}
Thus, for $r_n\to0$ in $H^{-1}$,
\[
-K_n\Delta u_n+\lambda_nu_n^+
=(u_n^+)^5+\mu(u_n^+)^{q-1}+r_n,
\]
and
\[
K_n=a+b\norm{\nabla u_n}_2^2+b\ell(\norm{\nabla u_n}_2^2).
\]
Testing with $u_n^-$ and $u_n$ gives
\[
u_n^-\to0\text{ in }H_0^1,\qquad\sup_n|\lambda_n|<\infty.
\]
Extract so that $u_n\rightharpoonup u$ in $H_0^1$, $u_n\to u$ in $L^2\cap L^q$ and $\lambda_n\to\lambda$.
Then $u\geq0$ and $\norm u_2^2=c$.

\textit{Step 3: }
Write
\[
\norm{\nabla(u_n-u)}_2^2\to L\geq0,
\qquad \int_\Omega|u_n-u|^6\dd\to D\geq0.
\]
Then $K_n$ converges to
\[
K_*=a+b(\norm{\nabla u}_2^2+L)
+b\ell(\norm{\nabla u}_2^2+L).
\]
Then, quite similar to Lemma~\ref{defect-lemma} yields
\[
K_*L=D.
\]
If $L>0$, then
\[
\Sg D^{1/3}\leq L\Longrightarrow L^2\geq\Sg^3K_*\geq a\Sg^3.
\]
However, choosing $c$ so that $12Cc/a<\sqrt a\,\Sg^{3/2}/2$, \eqref{auxiliary-ps-bound} gives
\[
L\leq\limsup_{n\to\infty}\norm{\nabla u_n}_2^2
\leq\frac{12C}{a}c<\frac{\sqrt a\,\Sg^{3/2}}2,
\]
a contradiction. Hence $L=0$ and $u_n\to u$ in $H_0^1(\Omega)$.

\textit{Step 4: }
Strong convergence and \eqref{gradient-barrier} yield
\[
F(u)=\widehat\nu_c,\qquad \norm{\nabla u}_2^2<\rho/4,\qquad P(u)>0.
\]
Equation \eqref{F-derivative} and Lemma~\ref{regularity-lemma} give \eqref{auxiliary-equation}, positivity and regularity for $\widehat u_c$.
Finally, $T\geq\Lambda$ and \eqref{auxiliary-bounds} imply
\[
0<E(\widehat u_c)
=\widehat\nu_c-T(\norm{\nabla\widehat u_c}_2^2)
\leq Cc.
\]
We complete the proof.
\end{proof}

\begin{proposition}\label{compact-refined}
For sufficiently small $c>0$ and fixed $0<\theta\leq1$, every Palais--Smale bounded constrained sequence for $E_\theta$ at a level $d<\widehat\nu_c$ has a strongly convergent subsequence in $H_0^1(\Omega)$.
\end{proposition}
\begin{proof}
Writing $t=\norm{\nabla u}_2^2$. Suppose $\ell>0$. By \eqref{defect-size} and $\theta\leq1$, we obtain
\[
\ell\geq\ell(t)\geq\ell_0.
\]
If $P(u)>0$, then $u\in\Gc$, $E_\theta(u)\geq E(u)$, and
\[
d=E_\theta(u)+\frac{a+bt}3\ell+\frac b{12}\ell^2
\geq E(u)+T(t)=F(u)\geq\widehat\nu_c.
\]
If $P(u)\leq0$, \eqref{gradient-barrier} gives $t\geq\rho$; hence
\[
d\geq\Lambda+\frac a6t\geq\Lambda+\frac{a\rho}6
>\Lambda+Cc\geq\widehat\nu_c,
\]
where $c$ is small enough that $Cc<a\rho/12$.
Both alternatives contradict $d<\widehat\nu_c$. Therefore $\ell=0$.
\end{proof}

We now recall the external minimax result used in the following. Its Hilbert-space setting is
\[
W\hookrightarrow H_2=H_2'\hookrightarrow W',\qquad
W=H_0^1(\Omega),\quad H_2=L^2(\Omega),\quad
\mathcal P=\{u\in L^2(\Omega):u\geq0\}.
\]
The projection onto $\mathcal P$ is $u\mapsto u^+$, and $\Sc=\{u\in W:\norm{u^+}_{H_2}^2=c\}$.
An equivalent norm on $W$ makes the embedding norm at most one.

\begin{lemma}[Constrained monotonicity principle; {\cite[Theorem~4.5]{SongZou}}]\label{monotonicity-lemma}
Let $\mathcal I\subset(0,\infty)$ be an interval and
\[
J_\theta(u)=\mathcal A(u)-\theta\mathcal B(u)\in C^1(W,\R),\qquad \theta\in\mathcal I.
\]
Assume
\[
\mathcal B\geq0,\qquad
\mathcal A(u)\to\infty\ \text{or}\ \mathcal B(u)\to\infty
\quad\text{as }\norm u_W\to\infty.
\]
For fixed $v_0,v_1\in\Sc$, suppose
\[
\Gamma=\{\gamma\in C([0,1],\Sc):\gamma(0)=v_0,\ \gamma(1)=v_1\}\ne\varnothing
\]
and, for every $\theta\in\mathcal I$,
\[
m_\theta:=\inf_{\gamma\in\Gamma}\max_{t\in[0,1]}J_\theta(\gamma(t))
>\max\{J_\theta(v_0),J_\theta(v_1)\}.
\]
Then, for almost every $\theta\in\mathcal I$, there exists $(u_n)\subset\Sc$ with
\[
\sup_n\norm{u_n}_W<\infty,\qquad J_\theta(u_n)\to m_\theta,
\qquad d(J_\theta|_{\Sc})(u_n)\to0.
\]
\end{lemma}
This is the cited result in the positive-part constraint setting, not a new compactness assertion for the Kirchhoff functional. We verify its hypotheses in the next proposition.

\begin{proposition}\label{conditional-minimax}
Let $c>0$ satisfy the preceding small-mass requirements. Suppose that $v\in\Sc$ satisfies $P(v)<0$ and $E(v)<0$, and that
\begin{equation}\label{path-class}
\Gamma=\{\gamma\in C([0,1],\Sc):\gamma(0)=\widehat u_c,\ \gamma(1)=v\}
\end{equation}
is nonempty. Define
\begin{equation}\label{minimax-levels}
m_\theta=\inf_{\gamma\in\Gamma}\max_{t\in[0,1]}E_\theta(\gamma(t)),
\qquad m_c=m_1.
\end{equation}
If $m_c<\widehat\nu_c$, then $m_c$ is attained by a positive constrained critical point of $E$. Its energy is strictly greater than $\nu_c$.
\end{proposition}
\begin{proof}
\textit{Step 1: }
Since $P(\widehat u_c)>0$ and $P(v)<0$, every $\Gamma$ crosses $\{P=0\}$. By Proposition~\ref{geometry-prop}, we have
\begin{equation}\label{minimax-barrier}
m_\theta\geq\kappa_c\geq\frac{a\rho}{6}\qquad(0<\theta\leq1).
\end{equation}
By \eqref{auxiliary-location}, we have
\[
E(\widehat u_c)<\frac{a\rho}{12},\qquad E(v)<0.
\]
Continuity in $\theta$ gives $\theta_0\in(0,1)$ such that
\begin{equation}\label{endpoint-gap}
\max\{E_\theta(\widehat u_c),E_\theta(v)\}<\frac{a\rho}{8}
<\frac{a\rho}{6}\leq m_\theta
\quad(\theta_0\leq\theta\leq1).
\end{equation}

\textit{Step 2: }
For $\delta>0$, choose $\gamma_\delta\in\Gamma$ with
\[
\max_t E(\gamma_\delta(t))\leq m_c+\delta.
\]
Its compact image gives
\[
C_\delta:=\max_t\left\{\frac16\int_\Omega(\gamma_\delta(t)^+)^6\dd
+\frac\mu q\int_\Omega(\gamma_\delta(t)^+)^q\dd\right\}<\infty.
\]
Therefore
\[
m_c\leq m_\theta\leq m_c+\delta+(1-\theta)C_\delta.
\]
Let $\theta\rightarrow1$ and then $\delta\rightarrow0$. We obtain
\begin{equation}\label{level-continuity}
m_\theta\longrightarrow m_c\qquad(\theta\rightarrow1).
\end{equation}
Increasing $\theta_0$ if necessary ensures $m_\theta<\widehat\nu_c$ in $[\theta_0,1]$.

\textit{Step 3:}
We verify the Lemma~\ref{monotonicity-lemma}. Take
\[
\mathcal A(u)=\frac a2\norm{\nabla u}_2^2+\frac b4\norm{\nabla u}_2^4,
\qquad
\mathcal B(u)=\frac16\int_\Omega(u^+)^6\dd+\frac\mu q\int_\Omega(u^+)^q\dd.
\]
Then
\[
\mathcal A,\mathcal B\in C^1(W),\qquad\mathcal B\geq0,\qquad
\mathcal A(u)\to\infty\text{ as }\norm u_W\to\infty.
\]
The endpoints are independent of $\theta$; \eqref{path-class} and \eqref{endpoint-gap} verify the remaining hypotheses.For almost every $\theta\in(\theta_0,1)$, Lemma~\ref{monotonicity-lemma} and Proposition~\ref{compact-refined} give
\[
u_\theta\in\Sc,\qquad d(E_\theta|_{\Sc})(u_\theta)=0,
\qquad E_\theta(u_\theta)=m_\theta.
\]
Testing the equation with $u_\theta^-$ and using Lemma~\ref{regularity-lemma}, we have
\[
u_\theta>0,\qquad P_\theta(u_\theta)>0.
\]
Proposition~\ref{geometry-prop} thus implies
\begin{equation}\label{uniform-critical-bound}
\frac a6\norm{\nabla u_\theta}_2^2
\leq E_\theta(u_\theta)=m_\theta.
\end{equation}
By \eqref{level-continuity}, we prove the required uniform bound.

\textit{Step 4:}
Choose $\theta_n\rightarrow1$ in the full-measure set and put $u_n=u_{\theta_n}$.
The boundedness in $H_0^1(\Omega)$ gives
\[
\sup_n\bigl(\mathcal B(u_n)+\norm{\mathcal B'(u_n)}_{H^{-1}}\bigr)<\infty.
\]
By $E=E_{\theta_n}-(1-\theta_n)\mathcal B$, we obtain
\[
E(u_n)=m_{\theta_n}-(1-\theta_n)\mathcal B(u_n)\to m_c,
\]
and
\[
\norm{d(E|_{\Sc})(u_n)}\leq(1-\theta_n)\norm{\mathcal B'(u_n)}_{H^{-1}}\to0.
\]
Proposition~\ref{compact-refined} gives a strong limit $\widetilde u_c>0$ with energy $m_c$. Finally, taking $Cc<a\rho/12$, combining with \eqref{minimax-barrier}, consequently
\[
E(\widetilde u_c)=m_c\geq\kappa_c\geq\frac{a\rho}{6}
>\nu_c=E(u_c).
\]
The new critical point is therefore distinct from the ground state.
\end{proof}

Fix a positive $c_* = c_*(a,b,\mu,q,\Omega)$ satisfying all the finitely many small-mass requirements used in Sections~3--4.

\section{The second positive solution}\label{section-five}
Fix $0<c<c_*$. By Proposition~\ref{auxiliary-minimum},
$\widehat u_c\in C^1(\overline\Omega)$, $\Delta \widehat u_c\in L^\infty(\Omega)$ and $\widehat u_c>0$.
Choose $x_0\in\Omega$ and $0<R_0\leq1$ such that
\begin{equation}\label{bubble-ball}
B_{2R_0}(x_0)\Subset\Omega,
\qquad \widehat u_c(x)\geq\frac12\widehat u_c(x_0)\quad(x\in B_{2R_0}(x_0)).
\end{equation}
Let $\chi\in C_c^\infty(B_2(0))$ satisfy $0\leq\chi\leq1$ and $\chi=1$ on $B_1(0)$. For $0<\varepsilon<R<R_0$, set
\begin{equation}\label{bubble-definition}
U_\varepsilon(y)=3^{1/4}\left(\frac{\varepsilon}{\varepsilon^2+|y|^2}\right)^{1/2},
\qquad
v_{\varepsilon,R}(x)=\chi\left(\frac{x-x_0}{R}\right)U_\varepsilon(x-x_0).
\end{equation}
The Talenti profile \cite{Talenti} satisfies
\begin{equation}\label{talenti-identities}
-\Delta U_\varepsilon=U_\varepsilon^5,
\qquad
\int_{\R^3}|\nabla U_\varepsilon|^2\dd
=\int_{\R^3}U_\varepsilon^6\dd=\Sg^{3/2}.
\end{equation}

\begin{lemma}\label{bubble-estimates}
There are constants $C$ and $C_{\widehat u_c}$, independent of $R$ and $\varepsilon$, such that
\begin{gather}
\left|\|\nabla v_{\varepsilon,R}\|_2^2-\mathcal S^{3/2}\right|
\leq C\frac{\varepsilon}{R},\label{bubble-gradient}\\
\left|\int_\Omega v_{\varepsilon,R}^6\,dx-\mathcal S^{3/2}\right|
\leq C\frac{\varepsilon^3}{R^3},\label{bubble-critical}\\
\|v_{\varepsilon,R}\|_2^2\leq C\varepsilon R,
\quad \qquad
\norm{v_{\varepsilon,R}}_1\leq CR^2\sqrt{\varepsilon}.
\label{bubble-low-norms}
\end{gather}
Moreover,
\begin{align}
0\leq\int_\Omega \widehat u_cv_{\varepsilon,R}\dd
&\leq C_{\widehat u_c}R^2\sqrt\varepsilon,\label{mass-interaction}\\
\left|\int_\Omega\nabla \widehat u_c\cdot\nabla v_{\varepsilon,R}\dd\right|
&\leq C_{\widehat u_c}R^2\sqrt\varepsilon.\label{gradient-interaction}
\end{align}
There is also a fixed constant
\[
 k:=\frac{3^{5/4}}2\int_{B_1(0)}(1+|y|^2)^{-5/2}\,dy>0
\]
such that
\begin{equation}\label{favorable-interaction}
\int_\Omega \widehat u_cv_{\varepsilon,R}^5\dd
\geq k\,\widehat u_c(x_0)\sqrt\varepsilon.
\end{equation}
\end{lemma}
\begin{proof}
For $r=|x-x_0|\geq R>\varepsilon$, we have
\[
U_\varepsilon(r)\leq C\sqrt\varepsilon\,r^{-1},
\qquad |\nabla U_\varepsilon(r)|\leq C\sqrt\varepsilon\,r^{-2}.
\]
Consequently,
\[
\int_{|y|>R}|\nabla U_\varepsilon|^2\,dy
\leq C\varepsilon\int_R^\infty r^{-2}\,dr
\leq C\varepsilon/R.
\]
In $R<r<2R$,
\[
\int_{R<|x-x_0|<2R} U_\varepsilon(x-x_0)^2
\left|\nabla\chi\left(\frac{x-x_0}{R}\right)\right|^2\dd
\leq\frac C{R^2}\int_R^{2R}\frac\varepsilon{r^2}r^2\,dr
\leq C\varepsilon/R.
\]
and
\[
\left|\int_{R<|x-x_0|<2R} 2\chi\left(\frac{x-x_0}{R}\right) U_\varepsilon \nabla\chi\left(\frac{x-x_0}{R}\right)\cdot \nabla U_\varepsilon dx\right| \le \frac{C\varepsilon}{R}.
\]
These estimates and \eqref{talenti-identities} prove \eqref{bubble-gradient}. Similarly,
\[
\int_{|y|>R}U_\varepsilon^6\,dy
\leq C\varepsilon^3\int_R^\infty r^{-4}\,dr
\leq C\varepsilon^3/R^3,
\]
which proves \eqref{bubble-critical}.
Polar coordinates give
\[
\int_\Omega v_{\varepsilon,R}^2\dd
\leq C\varepsilon\int_0^{2R}\frac{r^2}{\varepsilon^2+r^2}\,dr
\leq C\varepsilon R
\]
and
\[
\int_\Omega v_{\varepsilon,R}\dd
\leq C\sqrt\varepsilon\int_0^{2R}
\frac{r^2}{\sqrt{\varepsilon^2+r^2}}\,dr
\leq CR^2\sqrt\varepsilon.
\]
Consequently,
\[
\int_\Omega \widehat u_c v_{\varepsilon,R}\,dx \le \norm{\widehat u_c}_\infty \norm{v_{\varepsilon,R}}_1
\]
\[
\left|\int_\Omega \nabla \widehat u_c \cdot \nabla v_{\varepsilon,R}\,dx\right|
= \left|\int_\Omega (\Delta \widehat u_c) v_{\varepsilon,R}\,dx\right|
\le \norm{\Delta \widehat u_c}_\infty \norm{v_{\varepsilon,R}}_1.
\]
Combining with \eqref{bubble-low-norms} proves \eqref{gradient-interaction}.

Finally, $\varepsilon<R$ and \eqref{bubble-ball} imply
\begin{align*}
\int_\Omega \widehat u_cv_{\varepsilon,R}^5\dd
&\geq\frac{\widehat u_c(x_0)}2\int_{B_\varepsilon(0)}U_\varepsilon(y)^5\,dy\\
&=\frac{3^{5/4}\widehat u_c(x_0)}2\sqrt\varepsilon
\int_{B_1(0)}(1+|y|^2)^{-5/2}\,dy=k\,\widehat u_c(x_0)\sqrt\varepsilon.
\end{align*}
This proves \eqref{favorable-interaction} ,which completes the proof.
\end{proof}

For $s\geq0$, define
\begin{equation}\label{mass-restoration}
z_{\varepsilon,s}=\widehat u_c+sv_{\varepsilon,R},\qquad
\tau_{\varepsilon,s}=\frac{\norm{z_{\varepsilon,s}}_2}{\sqrt c},\qquad
W_{\varepsilon,s}(x)=\tau_{\varepsilon,s}^{1/2}
z_{\varepsilon,s}(\tau_{\varepsilon,s}x).
\end{equation}
For $\widehat u_c,v_{\varepsilon,R}\geq0$ implies that
\[
\tau_{\varepsilon,s}\geq1,\qquad\Omega/\tau_{\varepsilon,s}\subset\Omega,
\qquad W_{\varepsilon,s}\in H_0^1(\Omega).
\]

Note that
\begin{equation}\label{critical-scaling}
\begin{gathered}
\norm{W_{\varepsilon,s}}_2^2=c,\qquad \norm{\nabla W_{\varepsilon,s}}_2^2=\norm{\nabla z_{\varepsilon,s}}_2^2,\\
\int_\Omega W_{\varepsilon,s}^6\dd=\int_\Omega z_{\varepsilon,s}^6\dd,\qquad
\int_\Omega W_{\varepsilon,s}^q\dd=\tau_{\varepsilon,s}^{-(6-q)/2}\int_\Omega z_{\varepsilon,s}^q\dd.
\end{gathered}
\end{equation}
The path $s\mapsto W_{\varepsilon,s}$ is continuous in $H_0^1(\Omega)$. In particular, At $s=0$, $W_{\varepsilon,0}=\widehat u_c$.

For a function $z$ and $\tau\geq1$, it gives
\[
\begin{split}
\int_{\R^3}|\tau^{1/2}z(\tau x)|^2\dd
&=\tau^{-2}\int_{\R^3}|z|^2\dd,\\
\int_{\R^3}|\nabla(\tau^{1/2}z(\tau x))|^2\dd
&=\int_{\R^3}|\nabla z|^2\dd,\\
\int_{\R^3}|\tau^{1/2}z(\tau x)|^p\dd
&=\tau^{p/2-3}\int_{\R^3}|z|^p\dd.
\end{split}
\]

\begin{lemma}\label{normalization-lemma}
For every fixed $M>0$, uniformly for $0\leq s\leq M$ and $0<\varepsilon<R<R_0$,
\begin{align}
0\leq\tau_{\varepsilon,s}^2-1
&\leq C\big(R^2\sqrt\varepsilon+R\varepsilon\big),\label{normalization-size}\\
0\leq\frac\mu q\big(1-\tau_{\varepsilon,s}^{-(6-q)/2}\big)
\int_\Omega \widehat u_c^q\dd
&\leq C\big(R^2\sqrt\varepsilon+R\varepsilon\big).
\label{normalization-loss}
\end{align}
where $C=C(c,\widehat u_c,M)$ is independent of $R$ and $\varepsilon$.
\end{lemma}
\begin{proof}
The Lemma~\ref{bubble-estimates} gives
\[
\tau_{\varepsilon,s}^2-1
=\frac{2s\int_\Omega \widehat u_cv_{\varepsilon,R}\dd
+s^2\norm{v_{\varepsilon,R}}_2^2}{c}
\leq C(R^2\sqrt\varepsilon+R\varepsilon).
\]
For $h\geq0$,
\[
0\leq1-(1+h)^{-(6-q)/4}\leq\frac{6-q}4h.
\]
Applying this inequality with $h=\tau_{\varepsilon,s}^2-1$ can obtain \eqref{normalization-loss}.
\end{proof}

\begin{proposition}\label{strict-path}
For every fixed $0<c<c_*$, there exist $M>0$, $0<R<R_0$ and $0<\varepsilon<R$ such that
\begin{equation}\label{strict-path-conclusions}
\max_{0\leq s\leq M}E(W_{\varepsilon,s})<\widehat\nu_c,
\qquad E(W_{\varepsilon,M})<0,
\qquad P(W_{\varepsilon,M})<0.
\end{equation}
\end{proposition}
\begin{proof}
\textit{Step 1:}
For this calculation, write $w=\widehat u_c$, $v=v_{\varepsilon,R}$ and
\[
g_\varepsilon=\int_\Omega\nabla w\cdot\nabla v\dd.
\]
Then
\[
\norm{\nabla(w+sv)}_2^2
=\norm{\nabla w}_2^2+2sg_\varepsilon+s^2\norm{\nabla v}_2^2,
\]
and
\begin{equation}\label{gradient-expansion}
\begin{split}
&\frac a2\norm{\nabla(w+sv)}_2^2+\frac b4\norm{\nabla(w+sv)}_2^4
-\frac a2\norm{\nabla w}_2^2-\frac b4\norm{\nabla w}_2^4\\
&\quad=\frac{a+b\norm{\nabla w}_2^2}{2}s^2\norm{\nabla v}_2^2
+\frac b4s^4\norm{\nabla v}_2^4\\
&\qquad\quad+\big(a+b\norm{\nabla w}_2^2\big)sg_\varepsilon
+bs^2g_\varepsilon^2+bs^3\norm{\nabla v}_2^2g_\varepsilon.
\end{split}
\end{equation}
For $w,v\geq0$, the binomial expansion gives
\[
(w+sv)^6\geq w^6+s^6v^6+6s^5wv^5,\qquad(w+sv)^q\geq w^q.
\]
Together with \eqref{critical-scaling} and \eqref{gradient-expansion}, we have
\begin{equation}\label{complete-path-bound}
\begin{split}
E(W_{\varepsilon,s})\leq{}&E(w)
+\frac{a+b\norm{\nabla w}_2^2}{2}s^2\norm{\nabla v}_2^2
+\frac b4s^4\norm{\nabla v}_2^4
-\frac{s^6}{6}\int_\Omega v^6\dd\\
&-s^5\int_\Omega wv^5\dd
+\big(a+b\norm{\nabla w}_2^2\big)sg_\varepsilon
+bs^2g_\varepsilon^2+bs^3\norm{\nabla v}_2^2g_\varepsilon\\
&+\frac\mu q\big(1-\tau_{\varepsilon,s}^{-(6-q)/2}\big)
\int_\Omega w^q\dd.
\end{split}
\end{equation}
Define
\begin{equation}\label{path-polynomial}
h(s)=\frac{a+b\norm{\nabla w}_2^2}{2}\Sg^{3/2}s^2
+\frac b4\Sg^3s^4-\frac16\Sg^{3/2}s^6.
\end{equation}
According to Lemma~\ref{bubble-cost-lemma}, its unique positive maximizer $s_*$ satisfies
\[
s_*^2=\frac{b\Sg^{3/2}
+\sqrt{b^2\Sg^3+4(a+b\norm{\nabla w}_2^2)}}2.
\]
Hence
\begin{equation}\label{polynomial-threshold}
\max_{s\geq0}h(s)=T(\norm{\nabla w}_2^2),
\qquad E(w)+h(s_*)=F(w)=\widehat\nu_c.
\end{equation}

\textit{Step 2:}
For fixed $M>0$ and $0\leq s\leq M$, Lemmas~\ref{bubble-estimates}--\ref{normalization-lemma} imply
\[
\norm{\nabla v}_2^2\leq\Sg^{3/2}+C,
\qquad |g_\varepsilon|\leq C_wR^2\sqrt\varepsilon.
\]
and
\[
\Big|\|\nabla v\|_2^4 - \Sg^3\Big|
= \Big|\|\nabla v\|_2^2 - \Sg^{3/2}\Big|
\Big(\|\nabla v\|_2^2 + \Sg^{3/2}\Big)
\leq C\varepsilon/R.
\]
Hence, we obtain
\begin{equation}\label{error-budget}
\begin{split}
E(W_{\varepsilon,s})\leq{}E(w)+h(s)
-s^5\int_\Omega wv^5\dd+\mathcal R(\varepsilon,R).
\end{split}
\end{equation}
where
\begin{equation}\label{error-definition}
\mathcal R(\varepsilon,R)=C_0R^2\sqrt\varepsilon+C_1\frac\varepsilon R+C_2R\varepsilon
+C_3R^4\varepsilon+C_4\frac{\varepsilon^3}{R^3}.
\end{equation}
The constants depend on the fixed $c,w,M,R_0$ but not on $R$ or $\varepsilon$.

\textit{Step 3: choice of $M$.}
Since $h(s)\to-\infty$, choose $M>2s_*+1$ such that
\begin{equation}\label{energy-endpoint-choice}
E(w)+h(M)<-2
\end{equation}
and
\begin{equation}\label{P-endpoint-choice}
\begin{split}
a\big(\norm{\nabla w}_2^2+M^2\Sg^{3/2}\big)
+b\big(\norm{\nabla w}_2^2+M^2\Sg^{3/2}\big)^2
-M^6\Sg^{3/2}<-2.
\end{split}
\end{equation}
Fix this $M$ and all constants in \eqref{error-budget}.

\textit{Step 4: choice of $R$ and $\varepsilon$.}
For $s\in [s_*/2,3s_*/2]$, \eqref{favorable-interaction} gives
\[
s^5\int_\Omega wv^5\dd\geq d_*\sqrt\varepsilon,
\qquad d_*=k\,w(x_0)(s_*/2)^5>0.
\]
Choose $0<R<R_0$ with
\begin{equation}\label{R-choice}
C_0R^2\leq d_*/4,
\end{equation}
and then $0<\varepsilon<R$ so small that
\begin{equation}\label{eq:epschoice}
 C_1\frac\varepsilon R+C_2R\varepsilon+C_3R^4\varepsilon+C_4\frac{\varepsilon^3}{R^3}
 \le\frac{d_*}{4}\sqrt\varepsilon.
\end{equation}
Equations \eqref{polynomial-threshold}, \eqref{error-budget} and \eqref{R-choice} imply
\begin{equation}\label{near-maximum-gap}
\sup_{s\in[s_*/2,3s_*/2]}E(W_{\varepsilon,s})
\leq\widehat\nu_c-\frac{d_*}{2}\sqrt\varepsilon
<\widehat\nu_c.
\end{equation}
In the compact set $K_M=[0,M]\setminus(s_*/2,3s_*/2)$, the uniqueness of the maximum gives
\[
\zeta:=\tfrac12\left(T(\norm{\nabla w}_2^2)-\max_{s\in K_M}h(s)\right)>0.
\]
For the fixed $R$, decrease $\varepsilon$ until $\mathcal R(\varepsilon,R)\leq\zeta$. Then
\begin{equation}\label{away-maximum}
\sup_{s\in K_M}E(W_{\varepsilon,s})\leq\widehat\nu_c-\zeta.
\end{equation}
Together, \eqref{near-maximum-gap} and \eqref{away-maximum} prove the strict maximum estimate.

\textit{Step 5:}
By \eqref{energy-endpoint-choice} and \eqref{error-budget} give $E(W_{\varepsilon,M})<0$ for small $\varepsilon$. Moreover, use $(w+Mv)^6\geq M^6v^6$, we have
\[
\begin{split}
P(W_{\varepsilon,M})\leq{}&a\norm{\nabla(w+Mv)}_2^2
+b\norm{\nabla(w+Mv)}_2^4
-M^6\int_\Omega v^6\dd.
\end{split}
\]
At fixed $R,M$,
\[
\norm{\nabla(w+Mv)}_2^2
\longrightarrow\norm{\nabla w}_2^2+M^2\Sg^{3/2},
\qquad \int_\Omega v^6\dd\longrightarrow\Sg^{3/2}.
\]
Hence, by \eqref{P-endpoint-choice} yields $P(W_{\varepsilon,M})<0$.  This proves \eqref{strict-path-conclusions},whence the thesis follows.
\end{proof}

Finally in this article, we complete the proof of Theorem~\ref{second-theorem}.
\begin{proof}[Proof of Theorem~\ref{second-theorem}]
Choose $M,R,\varepsilon$ as in Proposition~\ref{strict-path} and set
\[
v=W_{\varepsilon,M},\qquad\gamma(s)=W_{\varepsilon,Ms}\quad(0\leq s\leq1).
\]
Then
\[
\gamma\in\Gamma,\qquad E(v)<0,\qquad P(v)<0,
\]
moreover,
\[
m_c\leq\max_{0\leq s\leq1}E(\gamma(s))<\widehat\nu_c.
\]
Proposition~\ref{conditional-minimax} gives a positive normalized solution $\widetilde u_c$ and its multiplier $\widetilde\lambda_c$, with
\[
0<\nu_c<\kappa_c\leq m_c<\widehat\nu_c,
\]
which is \eqref{level-order}. Thus $\widetilde u_c\ne u_c$, as required.

It remains to consider $c\to0$. Write $t=\norm{\nabla\widetilde u_c}_2^2$. By \eqref{coercivity}, \eqref{auxiliary-bounds} and \eqref{minimax-barrier},
\[
\frac a6t\leq m_c<\widehat\nu_c\leq\Lambda+Cc,
\qquad
0<\frac{a\rho}{6}\leq m_c\leq\frac a2t+\frac b4t^2.
\]
Hence $t$ is bounded and $\liminf_{c\to0}t>0$. Since $\norm{\widetilde u_c}_2^2=c$,  the sequence is bounded in $H_0^1(\Omega)$; the mass constraint and the weak limit give
\[
\widetilde u_c\rightharpoonup0\quad\text{in }H_0^1(\Omega),
\]
which is \eqref{mp-weak-asymptotics}. Moreover, \eqref{interpolation} gives
\[
\int_\Omega\widetilde u_c^q\dd
\leq Cc^{(6-q)/4}=o(1).
\]
Testing \eqref{problem} with $\varphi>0$ yields
\[
\big[(a+bt)\lambda_1+\widetilde\lambda_c\big]
\int_\Omega\widetilde u_c\varphi\dd
=\int_\Omega(\widetilde u_c^5+\mu\widetilde u_c^{q-1})\varphi\dd>0.
\]
Testing with $\widetilde u_c$ and using $P(\widetilde u_c)>0$, we obtain
\[
-Cc\leq c\widetilde\lambda_c
=\frac{\mu(6-q)}{2q}\int_\Omega\widetilde u_c^q\dd-P(\widetilde u_c)
\leq Cc^{(6-q)/4}.
\]
Consequently, $c\widetilde\lambda_c\to0$ and $P(\widetilde u_c)\to0$, which implies,
\[
|\widetilde\lambda_c|=O(1).
\]
The tested equation and \eqref{energy-sixth} now give
\[
m_c=\frac a3t+\frac b{12}t^2+o(1).
\]
Since $t$ stays away from zero, Sobolev's inequality implies
\[
at+bt^2+o(1)\leq\Sg^{-3}t^3
\quad\Longrightarrow\quad\liminf_{c\to0}t\geq\ell_0.
\]
On the other hand,
\[
\frac a3t+\frac b{12}t^2+o(1)=m_c
<\Lambda+Cc=\frac a3\ell_0+\frac b{12}\ell_0^2+Cc.
\]
Strict monotonicity of $t\mapsto at/3+bt^2/12$ on $[0,\infty)$ gives $\limsup_{c\to0}t\leq\ell_0$. Hence
\[
t\longrightarrow\ell_0,
\qquad
m_c\longrightarrow\Lambda,
\]
which proves \eqref{mp-energy-asymptotics}.

It remains to prove \eqref{mp-bubble-asymptotics}. Testing \eqref{problem} with $\widetilde u_c$ gives
\[
\begin{aligned}
\int_\Omega\widetilde u_c^6=(a+bt)t+c\widetilde\lambda_c
-\mu\int_\Omega\widetilde u_c^q\dd\longrightarrow(a+b\ell_0)\ell_0>0.
\end{aligned}
\]
Since
\[
c\norm{\widetilde u_c}_\infty^4
\geq\int_\Omega\widetilde u_c^6\dd,
\]
we obtain
\[
\norm{\widetilde u_c}_\infty\longrightarrow\infty,
\qquad
\varepsilon_c\longrightarrow0.
\]
The definition of $v_c$ yields
\[
0\leq v_c\leq1,\qquad v_c(0)=1,
\]
\[
\int_{\R^3}|\nabla v_c|^2\,dy=t\longrightarrow\ell_0,
\qquad
\int_{\R^3}v_c^6\,dy
=\int_\Omega\widetilde u_c^6\dd
\longrightarrow(a+b\ell_0)\ell_0.
\]
Moreover,
\[
-(a+bt)\Delta v_c+\widetilde\lambda_c\varepsilon_c^2v_c
=v_c^5+\mu\varepsilon_c^{(6-q)/2}v_c^{q-1}
\quad\text{in }\Omega_c,
\qquad v_c=0\quad\text{on }\partial\Omega_c,
\]
with
\[
a+bt\longrightarrow a+b\ell_0,\qquad
\widetilde\lambda_c\varepsilon_c^2\longrightarrow0,\qquad
\varepsilon_c^{(6-q)/2}\longrightarrow0.
\]

If $\dist(x_c,\partial\Omega)/\varepsilon_c\to0$ along a subsequence, uniform boundary $C^{1,\alpha}$ estimates give
\[
1=v_c(0)\leq C\frac{\dist(x_c,\partial\Omega)}{\varepsilon_c}\longrightarrow0,
\]
a contradiction. If $\dist(x_c,\partial\Omega)/\varepsilon_c$ has a finite positive subsequential limit, then, after rotation and translation, the local limit domain is a half-space $H$, with
\[
-(a+b\ell_0)\Delta v=v^5\quad\text{in }H,
\qquad v=0\quad\text{on }\partial H,
\qquad v(0)=1.
\]
Consequently,
\[
(a+b\ell_0)\int_H|\nabla v|^2\,dy
=\int_Hv^6\,dy
\leq(a+b\ell_0)\ell_0,
\]
\[
\Sg\left(\int_Hv^6\,dy\right)^{1/3}
\leq\int_H|\nabla v|^2\,dy
=\frac1{a+b\ell_0}\int_Hv^6\,dy.
\]
Since $v\not\equiv0$ and \eqref{zero-threshold},
\[
\int_Hv^6\,dy
\geq\Sg^{3/2}(a+b\ell_0)^{3/2}
=(a+b\ell_0)\ell_0.
\]
Hence
\[
\int_Hv^6\,dy=(a+b\ell_0)\ell_0,
\qquad
\Sg\left(\int_Hv^6\,dy\right)^{1/3}
=\int_H|\nabla v|^2\,dy=\ell_0.
\]
Thus the zero extension of $v$ attains equality in the Sobolev inequality on $\R^3$, contradicting the strict positivity of nonzero Talenti extremals. Therefore
\[
\frac{\dist(x_c,\partial\Omega)}{\varepsilon_c}\longrightarrow\infty.
\]

Since $0\leq v_c\leq1$, uniform $W^{2,p}$ $(p<\infty)$ and Schauder estimates on fixed compact sets show that every subsequence has a further subsequence such that
\[
v_c\longrightarrow v\quad\text{in }C^2_{\mathrm{loc}}(\R^3),
\qquad
v_c\rightharpoonup v\quad\text{in }\mathcal D^{1,2}(\R^3),
\]
where
\[
-(a+b\ell_0)\Delta v=v^5,\qquad
0\leq v\leq1,\qquad v(0)=1=\max_{\R^3}v.
\]
As above,
\[
(a+b\ell_0)\int_{\R^3}|\nabla v|^2\,dy
=\int_{\R^3}v^6\,dy
\leq(a+b\ell_0)\ell_0,
\]
\[
\Sg\left(\int_{\R^3}v^6\,dy\right)^{1/3}
\leq\int_{\R^3}|\nabla v|^2\,dy
=\frac1{a+b\ell_0}\int_{\R^3}v^6\,dy.
\]
Using \eqref{zero-threshold} again, we obtain
\[
\int_{\R^3}v^6\,dy=(a+b\ell_0)\ell_0,
\qquad
\int_{\R^3}|\nabla v|^2\,dy=\ell_0.
\]
By the classification of Sobolev extremals {\cite[Theorem~5]{CNV}}, Hence $v$ is a Talenti bubble \cite{Talenti}. Since $v(0)=\max_{\R^3}v=1$,
\[
v(y)=\left(1+\frac{|y|^2}{3(a+b\ell_0)}\right)^{-1/2}.
\]
Finally,
\[
\begin{aligned}
\int_{\R^3}|\nabla(v_c-v)|^2\,dy
&=\int_{\R^3}|\nabla v_c|^2\,dy
-\int_{\R^3}|\nabla v|^2\,dy+o(1)\\
&=\ell_0-\ell_0+o(1)=o(1).
\end{aligned}
\]
Thus $v_c\to v$ strongly in $\mathcal D^{1,2}(\R^3)$. Since every subsequence has the same limit, the full family converges, which proves \eqref{mp-bubble-asymptotics} and completes the proof.

\end{proof}


\begin{thebibliography}{9}
\small
\raggedright
\bibitem{BartschSoave}
T. Bartsch, N. Soave, A natural constraint approach to normalized solutions of nonlinear Schr\"odinger equations and systems, J. Funct. Anal. 272 (2017) 4998--5037.

\bibitem{BCJS}
J. Borthwick, X. Chang, L. Jeanjean, N. Soave, Bounded Palais--Smale sequences with Morse type information for some constrained functionals, Trans. Amer. Math. Soc. 377 (2024) 4481--4517.

\bibitem{BrezisLieb}
H. Br\'ezis, E.H. Lieb, A relation between pointwise convergence of functions and convergence of functionals, Proc. Amer. Math. Soc. 88 (1983) 486--490.

\bibitem{BN}
H. Br\'ezis, L. Nirenberg, Positive solutions of nonlinear elliptic equations involving critical Sobolev exponents, Comm. Pure Appl. Math. 36 (1983) 437--477.

\bibitem{ChenTang}
S. Chen, X. Tang, Normalized solutions for Kirchhoff equations with Sobolev critical exponent and mixed nonlinearities, Math. Ann. 391 (2025) 2783--2836.

\bibitem{Ekeland}
I. Ekeland, On the variational principle, J. Math. Anal. Appl. 47 (1974) 324--353.

\bibitem{GT}
D. Gilbarg, N.S. Trudinger, \textit{Elliptic Partial Differential Equations of Second Order}, 2nd ed., Classics in Mathematics, Springer, Berlin, 2001.

\bibitem{Jeanjean97}
L. Jeanjean, Existence of solutions with prescribed norm for semilinear elliptic equations, Nonlinear Anal. 28 (1997) 1633--1659.

\bibitem{Jeanjean99}
L. Jeanjean, On the existence of bounded Palais--Smale sequences and application to a Landesman--Lazer-type problem set on $\R^N$, Proc. Roy. Soc. Edinburgh Sect. A 129 (1999) 787--809.

\bibitem{JeanjeanLe}
L. Jeanjean, T.T. Le, Multiple normalized solutions for a Sobolev critical Schr\"odinger equation, Math. Ann. 384 (2022) 101--134.

\bibitem{Kirchhoff}
G. Kirchhoff, \textit{Vorlesungen \"uber mathematische Physik: Mechanik}, 3rd ed., B.G. Teubner, Leipzig, 1883.

\bibitem{NTV14}
B. Noris, H. Tavares, G. Verzini, Existence and orbital stability of the ground states with prescribed mass for the $L^2$-critical and supercritical NLS on bounded domains, Anal. PDE 7 (2014) 1807--1838.

\bibitem{NTV19}
B. Noris, H. Tavares, G. Verzini, Normalized solutions for nonlinear Schr\"odinger systems on bounded domains, Nonlinearity 32 (2019) 1044--1072.

\bibitem{PV}
D. Pierotti, G. Verzini, Normalized bound states for the nonlinear Schr\"odinger equation in bounded domains, Calc. Var. Partial Differential Equations 56 (2017) 133.

\bibitem{PVY}
D. Pierotti, G. Verzini, J. Yu, Normalized solutions for Sobolev critical Schr\"odinger equations on bounded domains, preprint (2024).

\bibitem{ShenHe}
S. Shen, X. He, Normalized solutions for $p$-Kirchhoff equation with general nonlinearities on bounded domain, Opuscula Math. 46 (2026) 541--562.

\bibitem{SoaveSub}
N. Soave, Normalized ground states for the NLS equation with combined nonlinearities, J. Differential Equations 269 (2020) 6941--6987.

\bibitem{SoaveCrit}
N. Soave, Normalized ground states for the NLS equation with combined nonlinearities: the Sobolev critical case, J. Funct. Anal. 279 (2020) 108610.

\bibitem{SongZou}
L. Song, W. Zou, Two positive normalized solutions on star-shaped bounded domains to the Br\'ezis--Nirenberg problem, J. Differential Equations 460 (2026) 114169.

\bibitem{Talenti}
G. Talenti, Best constant in Sobolev inequality, Ann. Mat. Pura Appl. (4) 110 (1976) 353--372.

\bibitem{TanSunKhoutir}
R. Tan, J. Sun, S. Khoutir, Prescribed $L^2$-norm solutions for Kirchhoff equations with general nonlinearities on bounded domains, Appl. Math. Lett. 182 (2026) 110066.

\bibitem{WangChang}
Q. Wang, X. Chang, Multiplicity and least energy sign-changing normalized solutions for a Kirchhoff equation on bounded domains, preprint (2026).

\bibitem{Willem}
M. Willem, \textit{Minimax Theorems}, Progress in Nonlinear Differential Equations and Their Applications, vol. 24, Birkh\"auser, Boston, 1996.

\bibitem{Ye}
H. Ye, The sharp existence of constrained minimizers for a class of nonlinear Kirchhoff equations, Math. Methods Appl. Sci. 38 (2015) 2663--2679.
\bibitem{ZengZhang}
X. Zeng, Y. Zhang, Existence and uniqueness of normalized solutions for the Kirchhoff equation, Appl. Math. Lett. 74 (2017) 52--59.

\bibitem{ZhangBounded}
P. Zhang, Normalized solutions for Kirchhoff equations on bounded domains with Sobolev critical or subcritical exponent, Z. Angew. Math. Phys. 76 (2025) 120.

\bibitem{ZhangHan}
P. Zhang, Z. Han, Normalized ground states for Kirchhoff equations in $\R^3$ with a critical nonlinearity, J. Math. Phys. 63 (2022) 021505.

\bibitem{LionsLimit}
P.-L. Lions, The concentration-compactness principle in the calculus of variations. The limit case, Part 1, Rev. Mat. Iberoam. 1 (1985) 145--201.

\bibitem{StruweGlobal}
M. Struwe, A global compactness result for elliptic boundary value problems involving limiting nonlinearities, Math. Z. 187 (1984) 511--517.

\bibitem{WeiWu}
J. Wei, Y. Wu, Normalized solutions for Schr\"odinger equations with critical Sobolev exponent and mixed nonlinearities, J. Funct. Anal. 283 (2022) 109574.

\bibitem{PPVV}
B. Pellacci, A. Pistoia, G. Vaira, G. Verzini, Normalized concentrating solutions to nonlinear elliptic problems, J. Differential Equations 275 (2021) 882--919.

\bibitem{DeCosterEtAl}
C. De Coster, S. Dovetta, D. Galant, E. Serra, An action approach to nodal and least energy normalized solutions for nonlinear Schr\"odinger equations, Ann. Inst. H. Poincar\'e Anal. Non Lin\'eaire 43 (2026) 1339--1365.

\bibitem{LiLuoYang}
G. Li, X. Luo, T. Yang, Normalized solutions to a class of Kirchhoff equations with Sobolev critical exponent, Ann. Fenn. Math. 47 (2022) 895--925.

\bibitem{FengLiuZhang}
X. Feng, H. Liu, Z. Zhang, Normalized solutions for Kirchhoff type equations with combined nonlinearities: The Sobolev critical case, Discrete Contin. Dyn. Syst. 43 (2023) 2935--2972.

\bibitem{LiLi}
Y. Li, X. Li, Existence and asymptotic behaviors of normalized solutions for Kirchhoff equations with critical Sobolev exponent, J. Math. Anal. Appl. 547 (2025) 129286.

\bibitem{ZhangZhangZhong}
J. Zhang, J.J. Zhang, X. Zhong, Normalized solutions to Kirchhoff type equations with a critical growth nonlinearity, arXiv version 2 (2024).

\bibitem{LiZhouHan}
Q. Li, W. Zhou, Y. Han, Normalized solutions to a class of Kirchhoff type equations with a logarithmic perturbation, preprint (2026).

\bibitem{WangChang24}
Q. Wang, X. Chang, Normalized solutions of $L^2$-supercritical Kirchhoff equations in bounded domains, J. Geom. Anal. 34 (2024) 358.

\bibitem{ChangLiuYan}
X. Chang, M. Liu, D. Yan, Positive normalized solutions of Schr\"odinger equations with Sobolev critical growth in bounded domains, preprint (2025).

\bibitem{BartschQiZou}
T. Bartsch, S. Qi, W. Zou, Normalized solutions to Schr\"odinger equations with potential and inhomogeneous nonlinearities on large smooth domains, Math. Ann. 390 (2024) 4813--4859.

\bibitem{CNV}
D. Cordero-Erausquin, B. Nazaret, C. Villani, A mass-transportation approach to sharp Sobolev and Gagliardo--Nirenberg inequalities, Adv. Math. 182 (2004) 307--332.

\end{thebibliography}
\end{document}